\documentclass[10pt,letterpaper]{amsart}
\usepackage[T1]{fontenc}
\usepackage[utf8]{inputenc}
\usepackage{lmodern}
\usepackage{amsmath,amssymb,amsthm,mathtools}
\usepackage{enumitem}
\usepackage{algorithm}
\usepackage{algpseudocode}
\usepackage[most]{tcolorbox}

\tcbset{
  algobox/.style={
    enhanced,
    colback=black!3,
    colframe=black!15,
    boxrule=0.4pt,
    arc=2mm,
    left=2mm,
    right=2mm,
    top=1.5mm,
    bottom=1.5mm,
  }
}

\algrenewcommand{\algorithmicrequire}{\textbf{Input:}}
\algrenewcommand{\algorithmicensure}{\textbf{Output:}}
\usepackage{needspace}
\usepackage[letterpaper,pass]{geometry}
\usepackage[authoryear,round,semicolon]{natbib}
\setcitestyle{aysep={}}
\usepackage[hidelinks]{hyperref}
\numberwithin{equation}{section}
\newtheoremstyle{articlestatement}
  {\topsep}{\topsep}{\itshape}{}{\normalfont}{.}{.5em}
  {\thmname{\textsc{#1}}\thmnumber{ #2}\thmnote{ \normalfont(#3)}}
\theoremstyle{articlestatement}
\newtheorem{theorem}{Theorem}[section]
\newtheorem{corollary}[theorem]{Corollary}
\newtheorem{proposition}[theorem]{Proposition}
\newtheorem{lemma}[theorem]{Lemma}
\newtheorem{example}[theorem]{Example}
\newtheorem{remark}[theorem]{Remark}

\setlist[enumerate]{leftmargin=*,itemsep=5pt,topsep=5pt}
\allowdisplaybreaks[1]
\usepackage{xcolor,listings,tcolorbox,caption}
\usepackage{booktabs,tabularx,array,float}

\definecolor{codebg}{RGB}{248,248,248}
\definecolor{codeframe}{RGB}{220,220,220}
\definecolor{codenumbers}{RGB}{120,120,120}
\definecolor{wlkeyword}{RGB}{0,92,184}
\definecolor{wlstring}{RGB}{163,21,21}
\definecolor{wlcomment}{RGB}{90,90,90}
\lstdefinestyle{notebook}{
  language=Mathematica,
  basicstyle=\ttfamily\small,
  backgroundcolor=\color{codebg},
  keywordstyle=\color{wlkeyword}\bfseries,
  commentstyle=\color{wlcomment}\itshape,
  stringstyle=\color{wlstring},
  morekeywords={Module,Association,First,Solve,Join,Cancel,Expand,Factor,
    Exponent,Det,Thread,Coefficient,FullSimplify,TrueQ,Return},
  numbers=left,
  numberstyle=\scriptsize\color{codenumbers},
  numbersep=8pt,
  frame=single,
  rulecolor=\color{codeframe},
  framerule=0.35pt,
  framesep=4pt,
  xleftmargin=2.2em,
  xrightmargin=0.5em,
  framexleftmargin=1.6em,
  columns=fullflexible,
  keepspaces=true,
  showstringspaces=false,
  breaklines=true,
  breakatwhitespace=false,
  tabsize=2,
  captionpos=t,
  abovecaptionskip=4pt,
  belowcaptionskip=8pt,
  aboveskip=8pt,
  belowskip=7pt
}

\title[Algorithms for identifying classical orthogonal polynomials]
{The manufacture of examples III: algorithms for identifying classical orthogonal polynomials}
\author[G. Gordillo-N\'u\~nez]{G. Gordillo-N\'u\~nez}
\address{CMUC, Department of Mathematics, University of Coimbra,
\newline\hspace*{\parindent}3000-143 Coimbra, Portugal}
\email{up202310693@up.pt}
\thanks{Correspondence: G. Gordillo-N\'u\~nez, CMUC, Department of Mathematics,
University of Coimbra, 3000-143 Coimbra, Portugal.
Email: \href{mailto:up202310693@up.pt}{\texttt{up202310693@up.pt}}.
ORCID: \href{https://orcid.org/0000-0001-6422-0967}{0000-0001-6422-0967}.}
\subjclass[2020]{Primary 42C05; Secondary 33C45, 33D45, 39A13}
\keywords{Classical orthogonal polynomials, three-term recurrence,
Pearson equation, quadratic and $q$-quadratic lattices, inverse problem}
\date{}
\hypersetup{pdftitle={The manufacture of examples III: algorithms for identifying classical orthogonal polynomials},
pdfauthor={G. Gordillo-N\'u\~nez}}
\begin{document}

\begin{abstract}
Given only the three-term recurrence coefficients of an orthogonal polynomial family,
we seek a map $X$ and a Pearson pair $(\phi,\psi)$ for which its functional is
classical. We first recover candidates. For ordinary quadratic and $q$-quadratic maps,
including affine and $q$-linear maps, the first recurrence coefficients express all
parameters in terms of one or two unknowns. Later coefficients give polynomial equations
for these unknowns, which in the $q$ case include the parameter of the map itself.
We then test the candidates against the full recurrence or the Pearson moment equations.
For complete finite input, finitely many moments give an exact test. The resulting
algorithms explain calculations in the second paper of this series. Applications recover
Pearson equations for recurrences from Mellin transforms, continued fractions and
scattering, and determine the classical parameter ranges for two power-associated
recurrences. For Alhaidari's first infinite family we exclude ordinary and
non-root-of-unity $q$-maps. Its symmetric specialisations admit the alternating
description studied in the first paper of the series.
\end{abstract}

\maketitle

\section{Introduction}
The first two papers of this series began with families introduced by a limit or a
truncation and asked what accounts for their classicality. An alternating construction
explains the even and odd polynomials in several limits as $q\to-1$
\citep[Sections~2.1--2.3]{CGI}. For the finite para-families, two solutions of one
Pearson equation explain the two progressions in the support and the freedom in the
middle recurrence coefficients \citep[Sections~2--3]{CGII}. Calling the support a
bi-lattice records where the nodes lie. Giving the family a new name explains no
more about the free coefficient. Here we start at the other end. Suppose a calculation
gives us only $B_n,C_n$. We seek a map $X$ and a pair $(\phi,\psi)$ for which the
associated functional is classical. Our first step is to recover possible triples
from a few recurrence coefficients. Our second is to decide which of their Pearson
equations the functional actually satisfies.

This question has a history. \citet[Sections~3--5]{KS02} treat continuous, discrete and
$q$-discrete equations, and \citet[Sections~3.1--3.5]{Tch19} treats quadratic and
$q$-quadratic settings. Other routines compare recurrences with those of known classical
families \citep[Sections~3--4]{NTK26}. For related inverse criteria and their connection
with classical recurrence formulas, see \citet{Mb24,Mb25} and \citet[Section~2]{CG25}.
The choice made at the outset limits what a negative answer can establish. A catalogue
comparison can exclude every entry in the catalogue and still miss a Pearson equation
on another map. The equation-based routines select an operator or a polynomial basis
and may fit an affine change of the polynomial variable. In the $q$-routine of
\citet[Section~3.4, Algorithm~2]{Tch19}, $q$ is supplied. Here the map and pair are
both unknown. A parameter called $q$ in the input has as yet no claim to be the
$q$ of the map.

The classical formulas give the recurrence once the map and pair are known. We use
them in reverse. Wherever the formulas apply, we equate a few predicted coefficients
to the given ones and solve for the unknown parameters. Leaving this elimination to
a symbolic solver, as in the Gr\"obner basis step of
\citet[Algorithms~1--2, Steps~7--8]{Tch19}, makes it a black box for the reader.
Here the formulas show which entries determine each parameter and precisely where a
division can lose a solution for a short finite recurrence. They also leave a
separate question to settle. A triple which fits these entries may still fail at
the next one.

To state the problem, let $\mathcal P=\mathbb C[x]$ and write $\mathcal P'$ for its space of
linear functionals. A sequence of monic polynomials $P_n$ of degree $n$ is orthogonal for
$\mathbf u\in\mathcal P'$ if
\[
 \langle\mathbf u,P_nP_m\rangle=0,\qquad n\ne m,\qquad
 \langle\mathbf u,P_n^2\rangle\ne0.
\]
We call $\mathbf u$ regular when it admits such a sequence, and regular through degree $N$
when these conditions hold up to $N$. The functional may be complex. By Favard's theorem its
monic recurrence has the form
\begin{equation}\label{eq:TTRR}
 P_{n+1}(x)=(x-B_n)P_n(x)-C_nP_{n-1}(x),\qquad P_{-1}=0,\quad P_0=1.
\end{equation}
For an infinite sequence, $C_n\ne0$ for every $n\ge1$, and the normalisation $\langle\mathbf
u,1\rangle=1$ determines $\mathbf u$ uniquely. For complete finite input we are given
$B_0,\ldots,B_N$, the nonzero coefficients $C_1,\ldots,C_N$, and the terminal condition
$C_{N+1}=0$. The associated functional is regular through degree $N$ and satisfies
$P_{N+1}\mathbf u=0$, where $\langle f\mathbf u,p\rangle=\langle\mathbf u,fp\rangle$. The
terminal condition distinguishes complete finite data from the first few entries of a longer
recurrence. In either case we put $S_n=\sum_{k=0}^n B_k$.

We use the maps and polynomial operators of
\citet[Sections~4 and~6]{C26}.
For a set $U$ stable under translations by $\pm1/2$, put
\[
 Y(s)=X\left(s+\frac12\right),\qquad
 Z(s)=X\left(s-\frac12\right).
\]
We call the map admissible if $X(U)$ is infinite, $Y(s)\ne Z(s)$ on $U$, and the identities
\begin{equation}\label{eq:DS}
 \begin{aligned}
 (Dp)(X(s))&=\frac{p(Y(s))-p(Z(s))}{Y(s)-Z(s)},\\[7pt]
 (Sp)(X(s))&=\frac{p(Y(s))+p(Z(s))}{2}
 \end{aligned}
\end{equation}
define polynomial operators with
$\deg Dp\le\deg p-1$ and $\deg Sp\le\deg p$.
Here $x$ is the polynomial variable and $s$ specifies the two evaluations used by the
operators. A change of variable in a polynomial acts on $x$. We also include the
differential case $D=\mathrm d/\mathrm dx$, $S=\mathrm{Id}$. On functionals we use the dual
actions
\[
 \langle\mathbf D\mathbf u,p\rangle=-\langle\mathbf u,Dp\rangle,\qquad
 \langle\mathbf S\mathbf u,p\rangle=\langle\mathbf u,Sp\rangle.
\]

A regular functional, or a finite functional regular through
degree at least two, is classical for a triple $(X,\phi,\psi)$ if
\begin{equation}\label{eq:structural}
 \mathbf D(\phi\mathbf u)=\mathbf S(\psi\mathbf u),
 \qquad
 \deg\phi\le2,\quad\deg\psi\le1,\quad(\phi,\psi)\ne(0,0).
\end{equation}
We use the term \emph{Pearson equation} for \eqref{eq:structural}, which
\citet{C26} calls the \emph{structural equation}. Its weak form is
\begin{equation}\label{eq:pearson-weak}
 \langle\mathbf u,\phi Dp+\psi Sp\rangle=0,
 \qquad p\in\mathcal P.
\end{equation}
This is an identity on all polynomials, also for finite input.
Its connection with the corresponding Bochner equation is
given in \citet[Section~9]{C26}.

For ordinary maps, the differential case and non-root-of-unity
$q$-maps, $\psi$ has degree one for both infinite regular input
and complete finite input with $N\ge2$. Indeed, if $\psi$ is constant,
\eqref{eq:pearson-weak} at $p=1$ gives $\psi=0$. Since
$\deg D(x^k)=k-1$ for $k\ge1$, $D$ maps $\mathcal P$ onto
$\mathcal P$, so $\phi\mathbf u=0$. Testing against $1,x,x^2$
gives a homogeneous system for the coefficients of $\phi$ with
matrix $\left(\langle\mathbf u,x^{i+j}\rangle\right)_{i,j=0}^2$.
Regularity through degree two makes this matrix nonsingular, so
$\phi=0$, contrary to \eqref{eq:structural}. We may therefore
scale the pair to use the normalisation
\begin{equation}\label{eq:normalised-pair}
 \phi(x)=\phi_2x^2+\phi_1x+\phi_0,\qquad
 \psi(x)=x+\psi_0.
\end{equation}
The moment test will also allow an unnormalised pair.
The inverse classical problem is now the following.
\begin{changemargin}{1.5em}{1.5em}
\noindent
\emph{Given only $(B_n,C_{n+1})_{n\ge0}$ in \eqref{eq:TTRR},
find an admissible map $X$ and a Pearson pair
$(\phi,\psi)$ for which the associated functional
satisfies \eqref{eq:structural}, or rule out such a
description within the map classes considered.
All parameters of $X,\phi,\psi$, including $q$,
are unknowns to be recovered.}
\end{changemargin}

We consider the ordinary and $q$-quadratic maps
\[
 X(s)=\mathrm{c}_4s^2+\mathrm{c}_5s+\mathrm{c}_6,\qquad
 X(s)=\mathrm{c}_1q^s+\mathrm{c}_2q^{-s}+\mathrm{c}_3,
\]
together with their affine and $q$-linear cases and the differential operators. For
reconstruction we take $q\ne0$ outside the roots of unity and fix a choice of $q^{1/2}$. The
coefficients of a map need not be uniquely determined by its operators. We recover the
combinations that enter $D$ and $S$ and give a representative map for each set of values.

Sections~\ref{sec:quadratic} and~\ref{sec:q-inverse} give the necessary conditions
that generate the candidates. For ordinary maps we use $B_0,B_1,B_2,C_1,C_2$ to
express the remaining parameters in terms of $\phi_2$. Later sums $S_n$ give equations
for $\phi_2$ alone.
When $B_n$ is constant, we use later $C_n$ instead. For $q$-maps the same calculation
leaves one further unknown, $\alpha_1=(q^{1/2}+q^{-1/2})/2$.

Section~\ref{sec:verification} gives two tests for the candidates. For infinite
regular input we compare the full recurrence with the classical formulas. For complete
finite input we check finitely many Pearson moment equations.
Section~\ref{sec:procedure} combines these results into two algorithms and gives
three examples, beginning with the recovery of $q$ in Section~\ref{subsec:unknown-q-example}.
Sections~\ref{sec:applications} and~\ref{sec:conclusions} give applications and a
comparison with earlier methods. Appendix~\ref{app:q-elimination} describes the
\textsc{Mathematica} notebooks. Appendix~\ref{app:limits} shows how limits involving
$B_n,C_n$ help us find candidates for infinite recurrences.

\section{Necessary conditions for quadratic and affine maps}\label{sec:quadratic}

We begin by asking which ordinary maps and pairs the input permits. To obtain necessary
conditions, suppose that its functional is classical for a Pearson pair
\eqref{eq:normalised-pair} and an ordinary map
\begin{equation}\label{eq:quadratic-map}
 X(s)=\mathrm{c}_4s^2+\mathrm{c}_5s+\mathrm{c}_6.
\end{equation}
The classical recurrence formulas involve the three coefficients of $X$ through just two
quantities. With these and the coefficients of the pair, put
\[
 \begin{aligned}
 \beta&=\frac{\mathrm{c}_4}{4}, &\qquad
 \Delta&=\mathrm{c}_5^2-4\mathrm{c}_4\mathrm{c}_6,\\[7pt]
 d_n&=1+n\phi_2, &
 e_n&=2\beta n^2+\phi_1n+\psi_0.
 \end{aligned}
\]
We write $B_n,C_{n+1}$ for the given coefficients and $\widehat{B}_n,\widehat{C}_{n+1}$
for the expressions obtained from a proposed choice of these parameters.

By \citet[Theorem~7.8]{C26}, the predicted coefficients are
\begin{align}
 \widehat{B}_n
 &=\frac{ne_{n-1}}{d_{2n-2}}
   -\frac{(n+1)e_n}{d_{2n}}
   -2\beta n(n-1),
 \label{eq:Bn-quadratic}\\[7pt]
 \widehat{C}_{n+1}
 &=-\frac{(n+1)d_{n-1}}{d_{2n-1}d_{2n+1}}
   \phi^{[n]}\left(
     -\beta n^2-\frac{e_n}{d_{2n}}
   \right),
 \label{eq:Cn-quadratic}
\end{align}
for $n\ge1$, where
\[
 \phi^{[n]}(x)
 =\phi_2x^2+\left(\phi_1+6\beta nd_n\right)x
  +\phi(\beta n^2)
  +2\beta n\psi(\beta n^2)
  +\frac{n\Delta d_n}{4}.
\]
The initial coefficients are
\begin{equation}\label{eq:quad-initial}
 \widehat{B}_0=-\psi_0,
 \qquad
 \widehat{C}_1
 =-\frac{\phi\left(-\psi_0\right)}{d_1}.
\end{equation}

These formulas say exactly what has to be recovered. The six quantities
\begin{equation}\label{eq:params-quad}
 \beta,\quad\Delta,\qquad \phi_2,\quad\phi_1,\quad\phi_0,\quad\psi_0
\end{equation}
determine the operators and the pair. For $\beta\ne0$ we may take $X(s)=4\beta
s^2-\Delta/(16\beta)$. For $\beta=0$ and $\Delta\ne0$ we may take $X(s)=\sqrt{\Delta}\,s$,
and $\beta=\Delta=0$ gives the differential case.

We first equate the five predictions for $B_0,B_1,B_2,C_1,C_2$ to the corresponding
input entries and solve with $\phi_2$ left free. We then use a later sum $S_n$, or
a later $C_n$ when $B_n$ is constant, to restrict $\phi_2$ itself.

Such an equation is necessary only over the range where the classical formulas determine
the coefficients used to obtain it. Here $B_n$ uses moments
through degree $2n+1$ and $C_n$ through degree $2n$. On a regular range it suffices to have
$d_1,\ldots,d_{2n}\ne0$ for $B_0,\ldots,B_n$, and $d_1,\ldots,d_{2n-1}\ne0$ for
$C_1,\ldots,C_n$. Infinite regular classicality supplies all these conditions. Each lemma
specifies the range it uses, since for finite input an early zero can interrupt this
calculation.

\begin{lemma}[Initial parameters from the recurrence]\label{lem:quadratic-parameters}
Let the input recurrence be classical for an ordinary map \eqref{eq:quadratic-map} and the
normalised pair \eqref{eq:normalised-pair}. Suppose that $B_0,B_1,B_2,C_1,C_2$ are
available, that $C_1C_2\ne0$, and that $d_k=1+k\phi_2\ne0$ for $1\le k\le4$. Then the
parameters in \eqref{eq:params-quad} satisfy
\begin{equation}\label{eq:quadratic-reconstructed-data}
 \begin{aligned}
 \psi_0&=-B_0,\\[7pt]
 \beta&=
 \frac{
   (2\phi_2-1)B_0
   +2(1+\phi_2)B_1
   -(1+4\phi_2)B_2
 }{16(1+\phi_2)},\\[7pt]
 \phi_1&=
 \frac{
   (1-2\phi_2)B_0-(1+2\phi_2)B_1
 }2-2\beta,\\[7pt]
 \phi_0&=-(1+\phi_2)C_1
          -B_0\left(\phi_1+\phi_2B_0\right),\\[7pt]
 \Delta&=
 (B_0-B_1)^2-8\beta(B_0+B_1)+16\beta^2
 +4C_1-2(1+3\phi_2)C_2.
 \end{aligned}
\end{equation}
\end{lemma}

\begin{proof}
The initial equation $\widehat{B}_0=B_0$ fixes $\psi_0=-B_0$. With this value inserted,
the equations for $B_1$ and $B_2$ are linear in $\phi_1$ and $\beta$. The first reads
\[
 2\phi_1+4\beta=(1-2\phi_2)B_0-(1+2\phi_2)B_1.
\]
Eliminating $\phi_1$ from the second gives the displayed value of $\beta$ and hence
$\phi_1$. The equation for $C_1$ now determines $\phi_0$ by \eqref{eq:quad-initial}. Only
$\Delta$ is left in the equation for $C_2$, which reduces to
\[
 2d_3 C_2=(B_0-B_1)^2-8\beta(B_0+B_1)+16\beta^2+4C_1-\Delta.
\]
This gives \eqref{eq:quadratic-reconstructed-data} under the stated hypotheses.
\end{proof}

At this point a choice of $\phi_2$ fixes both the operators and the normalised
pair. The five entries used in the lemma leave that choice open, as the following
example illustrates.
\begin{example}[Initial para--Racah data]
\label{ex:inverse-PR-data}
The odd para--Racah recurrence of \citet{LVZ16} illustrates why the range in the lemma
matters. In the direct construction, the classical formulas give the coefficients before the
middle. The middle entries are determined from the two component functionals, and the rest
follow by reflection \citep[Proposition~2.7 and Section~3.2]{CGII}. We start from the
published recurrence and choose $N=2j+1\ge9$, so that all five initial coefficients and
$B_3$ precede the middle.

To specify the input, put $m=2j$, $b=-a-j$ and $d=-c-j$.
Away from the middle factors, the published recurrence is
\begin{align}
 \mathcal A_n
 &=\frac{
   (n+a+b)(n+a+c)(n+a+d)(n-m-1)
 }{(2n-m-1)(2n-m)},\notag\\[7pt]
 \mathcal C_n
 &=\frac{
   n(n+b+c-1)(n+b+d-1)(n+c+d-1)
 }{(2n-m-2)(2n-m-1)},\notag\\[7pt]
 B_n&=\mathcal A_n+\mathcal C_n-a^2,
 \qquad
 C_n=\mathcal A_{n-1}\mathcal C_n.
 \label{eq:PR-input}
\end{align}
Set $\mathcal C_0=\mathcal A_N=0$ and replace the middle
factors by
\[
 \mathcal A_j=\alpha K,
 \qquad
 \mathcal C_{j+1}=(1-\alpha)K,
 \qquad
 K=(j+1)(j+a+c)(a-c).
\]
Here $B_n$ is given for $0\le n\le N$ and $C_n$ for $1\le n\le N$, with $C_{N+1}=0$.
Assume $C_1,\ldots,C_N$ are nonzero. We use only these recurrence coefficients in the
reconstruction. Put $H=a(a+j)+c(c+j)$. Then $B_0=-H/2$, $B_1=B_0-j$ and
$B_2=B_0-(2j-1)$, while the first two $C_n$ are
\[
 \begin{aligned}
 C_1&=\frac{(a+c)(a+c+2j)\left(j^2-(a-c)^2\right)}{4(2j-1)},\\[7pt]
 C_2&=\frac{j(a+c+1)(a+c+2j-1)\left((j-1)^2-(a-c)^2\right)}
               {(2j-1)(2j-3)}.
 \end{aligned}
\]
If the functional is classical for an ordinary map and $d_1,\ldots,d_4$ are nonzero,
Lemma~\ref{lem:quadratic-parameters} expresses all remaining parameters in terms of
$\phi_2$. With $\psi_0=H/2$, these expressions are
\[
 \begin{aligned}
 \beta&=\frac{(6j-4)\phi_2-1}{16(1+\phi_2)},\qquad
 \phi_1=\phi_2 H+\frac{j(1+2\phi_2)}2-2\beta,\\[7pt]
 \phi_0&=\frac H2\left(\phi_1-\frac{\phi_2 H}{2}\right)-(1+\phi_2)C_1,\\[7pt]
 \Delta&=j^2+8\beta(H+j)+16\beta^2+4C_1-2(1+3\phi_2)C_2 .
 \end{aligned}
\]
The six parameters now depend only on $a,c,j$ and $\phi_2$. The mixture parameter $\alpha$
enters the middle coefficients, so it drops out of this initial calculation. To find the
possible values of $\phi_2$ we shall use $S_3$, which requires $d_5d_6\ne0$ as well. The
later verification will use the middle coefficients and therefore retain the dependence on
$\alpha$.
\end{example}

\subsection*{\texorpdfstring{When $B_n$ is not constant}{When Bn is not constant}}

To find the possible values of $\phi_2$, we sum the predicted $B_n$ before comparing
them with the input. The sum telescopes, so its numerator has lower degree than the
one obtained from a single $B_n$. We write $Q_{n}^{S}$ for the polynomial obtained
from a sum and $Q_{n}^{C}$ for the one obtained from $C_n$ in the constant case.
The given and predicted sums are
\begin{equation}
\label{eq:Bn-sums}
S_n=\sum_{k=0}^{n}B_k,
 \qquad
 \widehat{S}_n=\sum_{k=0}^{n}\widehat{B}_k.
\end{equation}
Summing \eqref{eq:Bn-quadratic}, the terms containing
$e_k/d_{2k}$ cancel in pairs. Together with
\eqref{eq:quad-initial}, this gives
\begin{equation}\label{eq:Sn-quadratic}
 \widehat{S}_n
 =-\frac{(n+1)e_n}{d_{2n}}
  -\frac{2\beta}{3}n(n+1)(n-1).
\end{equation}
After the substitutions from
\eqref{eq:quadratic-reconstructed-data}, the equation
$\widehat{S}_n=S_n$ gives a polynomial of degree at
most two in $\phi_2$.

\begin{lemma}[Necessary equations from $S_n$]\label{prop:quadratic-reconstruction}
Under the assumptions of Lemma~\ref{lem:quadratic-parameters}, let $n\ge3$. Suppose
$B_0,\ldots,B_n$ are available and $d_k=1+k\phi_2\ne0$ for $1\le k\le2n$. Put
\begin{equation}\label{eq:ordinary-cubic}
 Q_{n}^{S}(x)=a^{S}_{n,2}x^2+a^{S}_{n,1}x+a^{S}_{n,0},
\end{equation}
where
\begin{equation}\label{eq:ordinary-cubic-coefficients}
 \begin{aligned}
 a^{S}_{n,2}
 &=2nS_n
   +\frac{n(n-2)(n+1)^2}{2}S_1
   -\frac{n^2(n-1)(n+1)}{3}S_2,\\
 a^{S}_{n,1}
 &=(2n+1)S_n
   -\frac{(n^2-1)(n^2-4)}4B_0\\
 &\quad+\frac{n(n-2)(n+1)(n+5)}4S_1
   -\frac{n(n-1)(n+1)(n+8)}{12}S_2,\\
 a^{S}_{n,0}
 &=S_n
   -\frac{(n-2)(n-1)(n+1)}2B_0\\
 &\quad+\frac{n(n-2)(n+1)}2S_1
   -\frac{n(n-1)(n+1)}6S_2.
 \end{aligned}
\end{equation}
Here $S_n$ is given by \eqref{eq:Bn-sums}. Then $Q_{n}^{S}(\phi_2)=0$. For fixed $n\ge3$, the
polynomial $Q_{n}^{S}$ vanishes identically precisely when $B_0=B_1=B_2$ and $S_n=(n+1)B_0$. All
the $Q_{n}^{S}$ vanish identically precisely when $B_n$ is constant.
\end{lemma}

\begin{proof}
Substitute \eqref{eq:quadratic-reconstructed-data}
into \eqref{eq:Sn-quadratic}. Multiplication by
$(1+\phi_2)d_{2n}$ gives
\[
 Q_{n}^{S}(\phi_2)
 =(1+\phi_2)d_{2n}
  (S_n-\widehat{S}_n).
\]
The multiplier is nonzero and expansion gives \eqref{eq:ordinary-cubic-coefficients}. To see
when all three coefficients vanish, regard $a^{S}_{n,0}=a^{S}_{n,1}=a^{S}_{n,2}=0$ as a linear system in
$S_1,S_2,S_n$, with $B_0$ fixed. Its determinant and its solution are
\[
 \frac{n^2(n-1)^2(n-2)^2(n+1)^2}{8}\ne0,\qquad
 (S_1,S_2,S_n)=B_0(2,3,n+1).
\]
The first two equalities say that $B_0=B_1=B_2$. Taking differences in the last one recovers
$B_n=B_0$ if it holds at every index. For finite input the necessary equations apply at the
available indices in the stated range.
\end{proof}
Taking $n=3$ gives the first of these equations in terms of just four input coefficients.
\begin{equation}\label{eq:quadratic-Q2}
 \begin{aligned}
 Q_{3}^{S}(x)
 &=6(B_0+B_1-3B_2+B_3)x^2+(-B_0+9B_1-15B_2+7B_3)x\\
 &\quad-B_0+3B_1-3B_2+B_3.
 \end{aligned}
\end{equation}

\begin{example}[Para--Racah]\label{ex:inverse-PR}
Continue Example~\ref{ex:inverse-PR-data}, where
$N=2j+1\ge9$ and $H=a(a+j)+c(c+j)$.
Before the middle, summing $B_n=-(H+n(N-n))/2$ from \eqref{eq:PR-input} gives
\[
 S_n=-\frac{(n+1)H}{2}-\frac{n(n+1)(3N-2n-1)}{12}.
\]
It follows from \eqref{eq:quadratic-Q2} that $Q_{3}^{S}(x)=6x(1+2jx)$. When $d_1,\ldots,d_6$ are
nonzero, the only initial candidates are therefore $\phi_2=0$ and $\phi_2=-1/(2j)$.

At $\phi_2=-1/(2j)$ we obtain $\beta=-1/4$, $\Delta=0$ and $\psi_0=H/2$.
Reading $\phi_1,\phi_0$ from \eqref{eq:quadratic-reconstructed-data} gives
$(j^2-H)/(2j)$ and $-ac(a+j)(c+j)/(2j)$, respectively. A representative triple is
\[
 X(s)=-s^2,\qquad
 \phi(x)=-\frac{x^2-(j^2-H)x+ac(a+j)(c+j)}{2j},\qquad \psi(x)=x+\frac H2.
\]
This recovers the triple of \citet[Section~3.2]{CGII}. Its $d_n=1-n/(2j)$ first vanishes at
$n=N-1$, so every sum used before the middle lies in the permitted range. The second
candidate still has to be examined. For example, at $j=4$, $a=1$, $c=4/3$, $\alpha=1/3$, a
Pearson row is nonzero for $\phi_2=0$, whereas $\phi_2=-1/8$ passes the complete finite test
of Theorem~\ref{thm:finite-test}.
\end{example}

Under the hypotheses of the lemma, one nonzero $Q_{n}^{S}$ leaves at most two
values of $\phi_2$. Substituting its admissible roots in
\eqref{eq:quadratic-reconstructed-data} therefore gives all the candidates on
this branch. Further equations can only shorten the list.
There is a useful shortcut when $B_0=B_1=B_2=b$. The initial
formulas give $\beta=0$ and $\phi_1=-2\phi_2 b$, whence $\widehat{B}_n=b$ wherever
\eqref{eq:Bn-quadratic} applies. An infinite input with a later $B_n\ne b$ is therefore
excluded. For example, if $B_3=b$ and $B_4=b+\varepsilon$ with $\varepsilon\ne0$, then
$Q_{4}^{S}(x)=\varepsilon(1+x)(1+8x)$. Either root makes some $d_k$ vanish. For finite input such
a root may require a direct Pearson check. When $B_n=b$ throughout, every $Q_{n}^{S}$ vanishes and
the coefficients $C_n$ carry the information we need.

\subsection*{\texorpdfstring{When $B_n$ is constant}{When Bn is constant}}

Suppose $B_n=B_0$ for every $n$.
Lemma~\ref{lem:quadratic-parameters} then gives
$\beta=0$, provided its conditions on $d_k$ hold.
For infinite regular input those conditions are automatic,
so we first record the consequence for the map.

\begin{corollary}[Constant $B_n$ forces an affine map]
Suppose an infinite orthogonal polynomial sequence is
classical for a nonconstant map of the form
\eqref{eq:quadratic-map}.
If $B_n$ is constant, then $\beta=0$ and $X$ is affine.
\end{corollary}
\begin{proof}
Infinite regular classicality gives $d_k\ne0$
for every $k\ge0$.
Putting $B_0=B_1=B_2$ in
\eqref{eq:quadratic-reconstructed-data} therefore gives
$\beta=0$. Thus $\mathrm{c}_4=4\beta=0$.
Since the map is nonconstant, $\mathrm{c}_5\ne0$.
\end{proof}

With $B_n=B_0$, the parameters left by Lemma~\ref{lem:quadratic-parameters} take the form
\begin{equation}\label{eq:constantB-data}
 \begin{aligned}
 \psi_0&=-B_0, &\qquad \phi_1&=-2\phi_2 B_0,\\[7pt]
 \beta&=0, &\phi_0&=\phi_2B_0^2-(1+\phi_2)C_1,\\[7pt]
 && \Delta&=4C_1-2(1+3\phi_2)C_2 .
 \end{aligned}
\end{equation}
In particular $\psi(x)=x-B_0$ and $\phi(x)=\phi_2(x-B_0)^2-(1+\phi_2)C_1$. All the sums
$S_n$ already agree with their predictions for any admissible $\phi_2$. To find its possible
values we must now use the equations for $C_n$.

\begin{lemma}[Necessary equations when $B_n$ is constant]\label{prop:constantB-reconstruction}
Suppose Lemma~\ref{lem:quadratic-parameters} applies and $B_k=B_0$ at every input index. Let
$n\ge3$, assume $C_1,\ldots,C_n$ are available and nonzero, and suppose $d_k=1+k\phi_2\ne0$
for $1\le k\le2n-1$. Define
\begin{equation}\label{eq:constantB-cubic}
 Q_{n}^{C}(x)=a^{C}_{n,3}x^3+a^{C}_{n,2}x^2+a^{C}_{n,1}x+a^{C}_{n,0},
\end{equation}
where
\begin{equation}\label{eq:constantB-cubic-coefficients}
 \begin{aligned}
 a^{C}_{n,3}
 &=-3n(n-2)(n-1)^2C_2,\\
 a^{C}_{n,2}
 &=2n^2(n-2)^2C_1
   +\left(8(n-1)^2-2\right)C_n\\
 &\quad-n(n-1)(n^2+3n-7)C_2,\\
 a^{C}_{n,1}
 &=2(n-1)\left(
   4C_n+2n(n-2)C_1-n^2C_2
 \right),\\
 a^{C}_{n,0}
 &=2C_n+2n(n-2)C_1-n(n-1)C_2.
 \end{aligned}
\end{equation}
Then $Q_{n}^{C}(\phi_2)=0$. For fixed $n\ge3$, $Q_{n}^{C}$ is identically zero if and
only if $C_1=C_2=C_n=0$. In particular, its cubic coefficient is nonzero for regular input.
\end{lemma}

\begin{proof}
With the parameters in \eqref{eq:constantB-data},
the classical formula \eqref{eq:Cn-quadratic} becomes
\[
 \widehat{C}_n
 =\frac{nd_{n-2}}{d_{2n-3}d_{2n-1}}
  \left(
   (1+\phi_2)C_1
   -\frac{(n-1)\Delta d_{n-1}}4
  \right).
\]
Substitute the expression for $\Delta$ from
\eqref{eq:constantB-data}. Clearing denominators gives
\[
 Q_{n}^{C}(\phi_2)
 =2d_{2n-3}d_{2n-1}
  (C_n-\widehat{C}_n).
\]
Expanding gives
\eqref{eq:constantB-cubic-coefficients}.
The multiplier is nonzero under the stated conditions,
which proves the equivalence.

If $Q_{n}^{C}$ is identically zero, its cubic coefficient
first gives $C_2=0$. The equations
$a^{C}_{n,0}=a^{C}_{n,1}=0$ then give $C_1=C_n=0$.
The converse follows directly from the displayed
coefficients.
\end{proof}
At $n=3$, removal of the factor $1+3x$ gives
\begin{equation}\label{eq:constantB-quadratic}
 \frac{Q_{3}^{C}(x)}{2(1+3x)}
 =-6C_2x^2+(3C_1-9C_2+5C_3)x+3C_1-3C_2+C_3 .
\end{equation}
At $x=\phi_2$ the factor that we cancel is $d_3$, which is nonzero under the
hypotheses of the lemma.

\begin{example}[Para--Krawtchouk]\label{ex:inverse-PK}
Consider the odd para--Krawtchouk recurrence introduced
in \citet{VZ12} and identified within the classical theory
in \citet[Section~3.1]{CGII}.
Take odd $N\ge7$ and put $m=N-1$.
The coefficients $C_1,C_2,C_3$ then precede the middle
coefficient. We use them without assuming the map or
the Pearson pair.

The input is
\[
 B_n=\frac{m+\gamma}{2},
 \qquad
 C_n=
 \frac{
   n(N+1-n)\left((N+1-2n)^2-\gamma^2\right)
 }{4(N-2n)(N-2n+2)}.
\]
The ranges are $0\le n\le N$ for $B_n$ and
$1\le n\le N$ for $C_n$, with $C_{N+1}=0$.
Assume $C_1,\ldots,C_N$ are nonzero.

Since $B_n$ is constant, we use
Lemma~\ref{prop:constantB-reconstruction}.
The first three coefficients are
\[
 \begin{aligned}
 C_1&=\frac{m^2-\gamma^2}{4(m-1)},\\
 C_2&=
 \frac{
   m\left((m-2)^2-\gamma^2\right)
 }{2(m-3)(m-1)},\\
 C_3&=
 \frac{
   3(m-1)\left((m-4)^2-\gamma^2\right)
 }{4(m-5)(m-3)}.
 \end{aligned}
\]
Under the conditions $d_1,\ldots,d_5\ne0$,
substitution into \eqref{eq:constantB-quadratic}
gives, after removing a nonzero constant,
\[
 (m\phi_2+1)
 \left(
   (m-5)\left((m-2)^2-\gamma^2\right)\phi_2
   +4(\gamma^2-1)
 \right)=0.
\]
For the root $\phi_2=-1/m$, equation~\eqref{eq:constantB-data} gives $\beta=0$ and
$\Delta=4$. Thus the affine step is $2$, and the coefficients of the pair give
\[
 X(s)=2s,\qquad
 \phi(x)=-\frac{x^2}{m}+\frac{m+\gamma}{m}x-\frac{m+\gamma}{2},\qquad
 \psi(x)=x-\frac{m+\gamma}{2}.
\]
This recovers the data of \citet[Section~3.1]{CGII}. For this triple $d_n=1-n/m$ vanishes
only at $n=N-1$. Since $m\ge6$, all five divisors used above are nonzero. A full check still
includes the middle coefficients by Theorem~\ref{thm:finite-test}.

The other root can give a second description of the same functional. At $\gamma=1$ it gives
$\phi_2=0$, so \eqref{eq:constantB-data} yields $\beta=0$ and $\Delta=1$. The resulting
triple is
\[
 X(s)=s,\qquad \phi(x)=-N/4,\qquad \psi(x)=x-N/2.
\]
Here every $d_n=1$. The nodes are $0,\ldots,N$ with weights $2^{-N}\binom Ns$, and this
candidate too passes the full check.
\end{example}

For constant $B_n$, \eqref{eq:constantB-quadratic} again leaves at most two values
of $\phi_2$. Each gives an affine step through \eqref{eq:constantB-data}, or the
differential case if $\Delta=0$. The example shows why both roots matter.
Together the two branches account for every ordinary candidate in the ranges of the
lemmas. Each has matched only the entries used to construct it. Section~\ref{sec:verification}
decides whether it gives classicality for the full input. We first carry out the
corresponding reconstruction for $q$-maps.

\section{\texorpdfstring{Necessary conditions for $q$-quadratic maps}{Necessary conditions for q-quadratic maps}}\label{sec:q-inverse}

For $q$-maps the initial coefficients leave two unknowns, $\phi_2$ and $\alpha_1$.
The latter determines the possible values of $q$. As in Section~\ref{sec:quadratic}, later sums
$S_n$ or, for constant $B_n$, later coefficients $C_n$ give the necessary equations.
We denote the corresponding polynomials by $\widehat{Q}_{n}^{S}$ and
$\widehat{Q}_{n}^{C}$. The map has the form
\begin{equation}\label{eq:q-lattice}
 X(s)=\mathrm{c}_1q^s+\mathrm{c}_2q^{-s}+\mathrm{c}_3,
 \qquad
 \Pi=\mathrm{c}_1\mathrm{c}_2,
\end{equation}
where $q\ne0$ is not a root of unity and
$\mathrm{c}_1,\mathrm{c}_2$ are not both zero.
Fix a half-step $t$ with $t^2=q$. The recurrence formulas involve $q$ through
\[
 \alpha_n=\frac{t^n+t^{-n}}{2},\qquad
 \gamma_n=\frac{t^n-t^{-n}}{t-t^{-1}}.
\]
Both are polynomials in the single unknown $\alpha_1$. Indeed, both sequences satisfy
$u_{n+1}=2\alpha_1u_n-u_{n-1}$, with initial values $\alpha_0=1$, $\gamma_0=0$ and
$\gamma_1=1$. The restriction on $q$ gives $\alpha_1(\alpha_1^2-1)\ne0$ and $\gamma_n\ne0$
for $n\ge1$. This lets us form the necessary equations directly in $\alpha_1$ and recover
$q$ afterwards.

Retain the normalisation of $\phi,\psi$ and the
sums in \eqref{eq:Bn-sums}. Define
\[
 \begin{aligned}
 d_n&=\phi_2\gamma_n+\alpha_n,\\[7pt]
 e_n&=(2\phi_2\mathrm{c}_3+\phi_1)\gamma_n
       +(\mathrm{c}_3+\psi_0)\alpha_n.
 \end{aligned}
\]
In particular, $d_0=1$ and $d_1=\phi_2+\alpha_1$.

By \citet[Theorem~7.5]{C26}, the predicted recurrence
coefficients are
\begin{align}
 \widehat{B}_n
 &=\mathrm{c}_3
   +\frac{\gamma_ne_{n-1}}{d_{2n-2}}
   -\frac{\gamma_{n+1}e_n}{d_{2n}},
 \label{eq:Bn-qquadratic}\\[7pt]
 \widehat{C}_{n+1}
 &=-\frac{\gamma_{n+1}d_{n-1}}
          {d_{2n-1}d_{2n+1}}
   \phi^{[n]}\left(
     \mathrm{c}_3-\frac{e_n}{d_{2n}}
   \right),
 \label{eq:Cn-qquadratic}
\end{align}
for $n\ge1$, where
\begin{equation}\label{eq:q-transformed-phi}
 \begin{aligned}
 \phi^{[n]}(\mathrm{c}_3+z)
 &=\left(
   (\alpha_1^2-1)\gamma_{2n}+\phi_2\alpha_{2n}
 \right)(z^2-2\Pi)\\
 &\quad+\left(
   (2\phi_2\mathrm{c}_3+\phi_1)\alpha_n
   +(\mathrm{c}_3+\psi_0)(\alpha_1^2-1)\gamma_n
 \right)z\\
 &\quad+\phi(\mathrm{c}_3)+2\phi_2\Pi.
 \end{aligned}
\end{equation}
The initial coefficients are
\begin{equation}\label{eq:q-initial}
 \widehat{B}_0=-\psi_0,
 \qquad
 \widehat{C}_1=-\frac{\phi(-\psi_0)}{d_1}.
\end{equation}

The unknown parameters are
\begin{equation}\label{eq:params-q}
 \alpha_1,\quad\mathrm{c}_3,\quad\Pi,\quad
 \phi_2,\quad\phi_1,\quad\phi_0,\quad\psi_0.
\end{equation}
The five initial coefficients again determine five of these quantities. We leave $\phi_2$
and $\alpha_1$ free and use later entries to constrain them. For infinite regular input all
$d_k$ are nonzero. For finite input the admissible range occurs in each lemma. At a root of
unity the expressions may have formal specialisations, but zeros of $\gamma_k$ and $d_k$
change the regularity argument \citep[Section~7.4 and Corollary~7.11]{C26}. Pearson alone
need not force an infinite regular functional to terminate in that case.
Section~\ref{subsec:moments} still allows a given map and pair to be tested there.

\begin{lemma}[Initial parameters with $q$ unknown]\label{lem:q-parameters}
Let the input recurrence be classical for the nonconstant map \eqref{eq:q-lattice} and the
normalised pair \eqref{eq:normalised-pair}. Take $q\ne0$ outside the roots of unity and fix
a compatible $t$ with $t^2=q$. Suppose that $B_0,B_1,B_2,C_1,C_2$ are available,
$C_1C_2\ne0$, and
\[
 \begin{aligned}
 \gamma_k&\ne0, &\qquad 1&\le k\le3,\\
 d_k=\phi_2\gamma_k+\alpha_k&\ne0, & 1&\le k\le4.
 \end{aligned}
\]
Then the parameters in \eqref{eq:params-q} satisfy
\begin{equation}\label{eq:q-reconstructed-data}
 \begin{aligned}
 \psi_0&=-B_0,\\[7pt]
 \mathrm{c}_3
 &=\frac{
   d_4S_2-\gamma_3d_2S_1+\gamma_3B_0
 }{8\alpha_1(\alpha_1^2-1)d_1},\\[7pt]
 \phi_1
 &=\frac{
   2(\alpha_1^2-1)\mathrm{c}_3-d_2S_1
   +2\alpha_1^2B_0
 }{2\alpha_1},\\[7pt]
 \phi_0&=-d_1C_1
          -B_0\left(\phi_1+\phi_2B_0\right),
 \end{aligned}
\end{equation}
and
\begin{equation}\label{eq:q-recovered-product}
 \Pi=
 \frac{(S_1-2\mathrm{c}_3)^2}{16\alpha_1^2}
 +\frac{
   2d_3C_2-\alpha_1\left((B_0-B_1)^2+4C_1\right)
 }{16\alpha_1(\alpha_1^2-1)},
\end{equation}
where $S_n$ is defined in \eqref{eq:Bn-sums}.
\end{lemma}

The proof uses the same elimination as Lemma~\ref{lem:quadratic-parameters}, now
with $\phi_2$ and $\alpha_1$ held fixed. Section~1 of the companion $q$-quadratic
\textsc{Mathematica} notebook gives the substitutions through the last one for
$\Pi$ (see Appendix~\ref{app:q-elimination}).

The solutions of $t^2-2\alpha_1t+1=0$ give the possible half-steps and $q=t^2$. For each
admissible choice we may take $X(s)=q^s+\Pi q^{-s}+\mathrm{c}_3$. Thus the recovered value
of $\Pi$ also decides whether the map is $q$-linear.

\subsection*{\texorpdfstring{When $B_n$ is not constant}{When Bn is not constant}}

Summing \eqref{eq:Bn-qquadratic} and using
\eqref{eq:q-initial} gives
\begin{equation}\label{eq:Sn-qquadratic}
 \widehat{S}_n
 =(n+1)\mathrm{c}_3
  -\gamma_{n+1}\frac{e_n}{d_{2n}}.
\end{equation}
Substitution of the reconstructed parameters makes
$\widehat{S}_n=S_n$ an equation in
$\phi_2,\alpha_1$, quadratic in $\phi_2$.

\begin{lemma}[Necessary equations for $\phi_2,\alpha_1$]\label{prop:q-reconstruction}
Assume Lemma~\ref{lem:q-parameters} applies. Let $n\ge3$, suppose $B_0,\ldots,B_n$ are
available, and assume
\[
 \begin{aligned}
 \gamma_k&\ne0, &\qquad 1&\le k\le n+1,\\
 d_k=\phi_2\gamma_k+\alpha_k&\ne0, & 1&\le k\le2n.
 \end{aligned}
\]
After substituting \eqref{eq:q-reconstructed-data}
into $e_n$, define
\begin{equation}\label{eq:q-polynomial-equations}
 \begin{aligned}
 \widehat{Q}_{n}^{S}(\phi_2,\alpha_1)
 &=8\alpha_1^2(\alpha_1^2-1)d_1\left(
   d_{2n}\left((n+1)\mathrm{c}_3-S_n\right)
   -\gamma_{n+1}e_n
 \right).
 \end{aligned}
\end{equation}
Then $\widehat{Q}_{n}^{S}$ is polynomial in both unknowns, of degree at most two in $\phi_2$, and
$\widehat{Q}_{n}^{S}(\phi_2,\alpha_1)=0$.

For a fixed $n\ge3$, $\widehat{Q}_{n}^{S}$ is identically
zero in both unknowns if and only if
\begin{equation}\label{eq:q-trivial-row}
 B_0=B_1=B_2,
 \qquad
 S_n=(n+1)B_0.
\end{equation}
Consequently, all the polynomials $\widehat{Q}_{n}^{S}$
are identically zero if and only if $B_n$ is
constant.
\end{lemma}

\begin{proof}
Equation~\eqref{eq:Sn-qquadratic} gives
\[
 \widehat{Q}_{n}^{S}(\phi_2,\alpha_1)
 =8\alpha_1^2(\alpha_1^2-1)d_1d_{2n}
  \left(\widehat{S}_n-S_n\right).
\]
The multiplier is nonzero under the assumptions,
so the two equations are equivalent.
Substitution shows that the expression is polynomial
in $\phi_2,\alpha_1$, with degree at most two
in $\phi_2$.

To test whether $\widehat{Q}_{n}^{S}$ vanishes as a polynomial, regard $\alpha_k$ and $\gamma_k$ as
polynomials in $a=\alpha_1$. Their recurrence gives $\alpha_k'(1)=k^2$ and
$\gamma_k'(1)=k(k^2-1)/3$, where the prime denotes differentiation with respect to $a$.
Holding $\phi_2$ fixed and differentiating the cleared polynomial gives
\[
 \left.\frac1{16}\frac{\partial\widehat{Q}_{n}^{S}(\phi_2,a)}{\partial a}\right|_{a=1}
 =-Q_{n}^{S}(\phi_2).
\]
Evaluation at $a=1$ takes place after the denominators have been cleared. It therefore tests
a polynomial identity without requiring $a=1$ to be an admissible map parameter.

If $\widehat{Q}_{n}^{S}$ is identically zero, so is $Q_{n}^{S}$.
Lemma~\ref{prop:quadratic-reconstruction} therefore gives
\[
 S_1=2B_0,\qquad
 S_2=3B_0,\qquad
 S_n=(n+1)B_0,
\]
which is equivalent to \eqref{eq:q-trivial-row}.
Conversely, these equalities give
$\mathrm{c}_3=B_0$, $\phi_1=-2\phi_2B_0$ and
$e_n=0$, so $\widehat{Q}_{n}^{S}$ is identically zero.
Applying this at every index proves the final
assertion.
\end{proof}

If $B_4$ is available and $d_1,\ldots,d_8$ are nonzero, we may begin with
$\widehat{Q}_{3}^{S}(\phi_2,\alpha_1)=\widehat{Q}_{4}^{S}(\phi_2,\alpha_1)=0$.
We keep the whole solution set. If a parameter remains free, another sum or an
available $C_n$ gives a further condition on it.

\begin{example}[$q$-para--Racah]\label{ex:inverse-qPR}
Take the even $q$-para--Racah recurrence of \citet{LVZ18}, whose direct classical
description is given in \citet[Section~3.3]{CGII}. Write $p$ for its published parameter and
reserve $q$ for the unknown in the map. Suppose $p\ne0$ is not a root of unity, and put
$N=2j\ge10$, $r=j$, $\ell=j-1$, $m=N-1=r+\ell$. With $b=a^{-1}p^{-r}$ and
$d=c^{-1}p^{-\ell}$, define the elementary symmetric functions by
\[
 (1-az)(1-bz)(1-cz)(1-dz)=1-E_1z+E_2z^2-E_3z^3+E_4z^4,
\]
so that $E_4=p^{-m}$.

Away from the middle factors, the published
recurrence is
\begin{align}
 \mathcal A_n
 &=\frac{
   (1-abp^n)(1-acp^n)(1-adp^n)(1-E_4p^{n-1})
 }{
   a(1-E_4p^{2n-1})(1-E_4p^{2n})
 },\notag\\
 \mathcal C_n
 &=\frac{
   a(1-p^n)(1-bcp^{n-1})(1-bdp^{n-1})(1-cdp^{n-1})
 }{
   (1-E_4p^{2n-2})(1-E_4p^{2n-1})
 },\notag\\
 B_n&=\frac{a+a^{-1}-\mathcal A_n-\mathcal C_n}{2},
 \qquad
 C_n=\frac{\mathcal A_{n-1}\mathcal C_n}{4}.
 \label{eq:qPR-input}
\end{align}
Set $\mathcal C_0=\mathcal A_N=0$ and replace
the middle factors by
\[
 \mathcal A_j=\alpha K,
 \qquad
 \mathcal C_j=(1-\alpha)K,
 \qquad
 K=-\frac{(p^j-1)(acp^j-1)(ap-c)}
          {acp^j(p-1)}.
\]
Here $\alpha$ is the functional combination coefficient,
not the unknown $\alpha_1$.
The ranges are $0\le n\le N$ for $B_n$ and
$1\le n\le N$ for $C_n$, with $C_{N+1}=0$.
Assume all displayed expressions are defined and
$C_1,\ldots,C_N$ are nonzero.

Before the middle, the sums are
\begin{equation}\label{eq:qPR-diagonal-sum}
 S_n=
 \frac{(1-p^{n+1})(E_1-E_3p^n)}
      {2(1-p)(1-E_4p^{2n})},
 \qquad 0\le n<j.
\end{equation}
This supplies $B_0=S_0$, $B_1=S_1-S_0$ and
$B_2=S_2-S_1$.
Together with $C_1,C_2$ from \eqref{eq:qPR-input},
these give the parameters in
Lemma~\ref{lem:q-parameters} as functions of
$\phi_2,\alpha_1$.

Assuming $d_1,\ldots,d_8\ne0$, use $S_3,S_4$
in \eqref{eq:q-polynomial-equations}.
The resulting equations admit a solution satisfying
\[
 4p\alpha_1^2-(p+1)^2=0,
 \qquad
 (p+1)(E_4-1)\phi_2
 -(p-1)(1+E_4)\alpha_1=0.
\]
Choose $\tau$ with $\tau^2=p$ and take
\[
 \alpha_1=\frac{\tau+\tau^{-1}}2,
 \qquad
 \phi_2=
 \frac{(\tau-\tau^{-1})(1+E_4)}{2(E_4-1)}.
\]
Equations~\eqref{eq:q-reconstructed-data}--\eqref{eq:q-recovered-product} now give
$\mathrm{c}_3=0$, $\Pi=1/4$ and
\[
 \begin{aligned}
 \phi(x)
 &=\frac{\tau-\tau^{-1}}{4(E_4-1)}
   \left(
    2(1+E_4)x^2-(E_1+E_3)x+E_2-1-E_4
   \right),\\
 \psi(x)&=x+\frac{E_1-E_3}{2(E_4-1)}.
 \end{aligned}
\]
The half-step equation now gives $t=\tau$ or $\tau^{-1}$ and $q=p$ or $p^{-1}$. Taking
$\mathrm{c}_1=\mathrm{c}_2=1/2$ gives the representative $X(s)=(p^s+p^{-s})/2$ from
\citet[Section~3.3]{CGII}. Here $d_n=(E_4\tau^n-\tau^{-n})/(E_4-1)$ vanishes only at
$n=m=N-1$. Since $m\ge9$, the eight divisors used above are nonzero. The middle entries,
which depend on $\alpha$, remain part of the finite test in Theorem~\ref{thm:finite-test}.
\end{example}

This example gives a solution of the two equations. To find every solution one must keep
both unknowns: even though the equations are quadratic in $\phi_2$, their coefficients are
polynomials in $\alpha_1$ and depend on the input parameters. A displayed $p$ in the
recurrence is a useful clue, but each proposed half-step still has to satisfy the equations.

\subsection*{\texorpdfstring{When $B_n$ is constant}{When Bn is constant}}
The constant case again turns the calculation from $S_n$ to $C_n$. Under the assumptions of
Lemma~\ref{lem:q-parameters}, substitution of $B_k=B_0$ at every input index gives
\begin{align}
 \mathrm{c}_3&=B_0,\qquad \psi_0=-B_0,\qquad \phi_1=-2\phi_2B_0,\notag\\[7pt]
 \phi_0&=\phi_2B_0^2-d_1C_1,\label{eq:q-constant-data}\\[7pt]
 \Pi&=\frac{d_3C_2-2\alpha_1C_1}{8\alpha_1(\alpha_1^2-1)} .
       \label{eq:q-constant-product}
\end{align}
Thus $\psi(x)=x-B_0$ and $\phi(x)=\phi_2(x-B_0)^2-d_1C_1$. These identities give $e_n=0$ at
every index, so the sum equations are already satisfied. There is still a genuine choice of
map: the computed product $\Pi$ may be nonzero even when $B_n$ is constant.

\begin{lemma}[Necessary equations for constant $B_n$]\label{prop:q-constant}
Under the assumptions of Lemma~\ref{lem:q-parameters},
suppose $B_k=B_0$ at every input index and use
the parameters in
\eqref{eq:q-constant-data}--\eqref{eq:q-constant-product}.
Let $n\ge3$, suppose $C_1,\ldots,C_n$ are
available and nonzero, and assume
\[
 \begin{aligned}
 \gamma_k&\ne0, &\qquad 1&\le k\le n,\\
 d_k=\phi_2\gamma_k+\alpha_k&\ne0, & 1&\le k\le2n-1.
 \end{aligned}
\]
Define
\begin{equation}\label{eq:q-constant-cubic}
 \begin{aligned}
 \widehat{Q}_{n}^{C}(\phi_2,\alpha_1)
 &=2\alpha_1d_{2n-3}d_{2n-1}C_n+2\alpha_1\gamma_n\gamma_{n-2}
          d_{n-2}d_nC_1\\
          &\quad-\gamma_n\gamma_{n-1}
          d_{n-2}d_{n-1}d_3C_2.
 \end{aligned}
\end{equation}
Then $\widehat{Q}_{n}^{C}$ is a polynomial in both unknowns, of degree at most three in $\phi_2$,
and $\widehat{Q}_{n}^{C}(\phi_2,\alpha_1)=0$. For each allowed $\alpha_1$, it vanishes identically
in $\phi_2$ precisely when $C_1=C_2=C_n=0$. Its degree in $\phi_2$ is exactly three for
regular input.
\end{lemma}

As in Lemma~\ref{prop:constantB-reconstruction}, clearing the denominators of
$C_n-\widehat{C}_n$ gives the polynomial. Section~4 of the $q$-quadratic notebook
works out its coefficients and checks when it vanishes identically.

At $n=3$, cancellation of the nonzero factor $2\alpha_1d_3$ gives
\begin{equation}\label{eq:q-constant-quadratic}
 \begin{aligned}
 \frac{\widehat{Q}_{3}^{C}(\phi_2,\alpha_1)}{2\alpha_1d_3}
 &=-2\alpha_1\gamma_3C_2\phi_2^2+\left(
   \gamma_5C_3+\gamma_3C_1-\gamma_3^2C_2
 \right)\phi_2\\
 &\quad+\alpha_5C_3
   +\alpha_1\gamma_3(C_1-\alpha_2C_2).
 \end{aligned}
\end{equation}
When $C_4$ is available and $d_1,\ldots,d_7$ are nonzero, we may start with this
quadratic and $\widehat{Q}_{4}^{C}=0$. Further coefficients restrict the same solution set.
The relation with the ordinary equation is particularly simple in this branch:
$\widehat{Q}_{n}^{C}(x,1)=Q_{n}^{C}(x)$, since at $\alpha_1=1$ the polynomials
$\alpha_k,\gamma_k$ have values $1,k$. As in the proof of
Lemma~\ref{prop:q-reconstruction}, this comparison is made after clearing denominators.

We keep the full solution set in $(\phi_2,\alpha_1)$, including any parameters
left free by these equations. Each admissible choice gives a triple to verify.

\section{Classicality tests for a fixed map and pair}\label{sec:verification}

Fix a candidate $(X,\phi,\psi)$. Sections~\ref{sec:quadratic} and~\ref{sec:q-inverse}
used only a few indices to construct it. We now ask whether the functional
$\mathbf u$ determined by the full recurrence satisfies its proposed Pearson
equation. The same tests apply to a triple obtained in any other way. We consider
infinite regular input, with $C_n\ne0$ for every $n\ge1$, and complete finite input
\begin{equation}\label{eq:finite-recurrence-input}
 B_0,\ldots,B_N,\qquad C_1\cdots C_N\ne0,\qquad C_{N+1}=0 .
\end{equation}
In the latter case $\mathbf u$ is regular through degree $N$ and $P_{N+1}\mathbf u=0$.
Knowing only an initial segment would leave its later moments undetermined.

For infinite regular input, Theorem~\ref{thm:infinite-verification} compares the
predicted and given coefficients at every index. Theorem~\ref{thm:finite-test}
tests Pearson directly on monomials, using moments computed from the recurrence.
For complete finite input the first $2N+2$ rows decide the equation on all
polynomials, even when a zero of $d_n$ leaves some middle coefficients outside
the recurrence formulas.

\subsection{The full recurrence test}

Use the normalisation \eqref{eq:normalised-pair} and denote the predicted coefficients by
$\widehat{B}_n,\widehat{C}_n$. The factor $d_n$ in those formulas is the leading
coefficient in the Pearson equation tested at $x^n$:
\[
 \phi D(x^n)+\psi S(x^n)
   =d_nx^{n+1}+\sum_{k=0}^{n}\vartheta_{n,k}x^k .
\]
Thus $d_n=1+n\phi_2$ for the ordinary and differential operators, and
$d_n=\phi_2\gamma_n+\alpha_n$ for the $q$-maps. Once the triple is given, these coefficients
determine whether Pearson can be solved successively for the moments.

\begin{theorem}[Verification through the full recurrence]\label{thm:infinite-verification}
Let $\mathbf u$ be the normalised functional of an infinite monic orthogonal sequence
with recurrence \eqref{eq:TTRR}. Take an admissible ordinary quadratic or affine
map, a $q$-quadratic or $q$-linear map with $q\ne0$ outside the roots of unity, or
the differential operators $D=\mathrm d/\mathrm dx$, $S=\mathrm{Id}$. For a
normalised pair \eqref{eq:normalised-pair}, $\mathbf u$ is classical with respect
to $(X,\phi,\psi)$ if and only if
\[
 d_n\ne0,\qquad
 B_n=\widehat{B}_n,\qquad
 C_{n+1}=\widehat{C}_{n+1},
 \qquad n\ge0.
\]
\end{theorem}

\begin{proof}
Since the input defines an infinite orthogonal polynomial
sequence, $C_n\ne0$ for every $n\ge1$.
If $\mathbf u$ is classical with respect to the candidate,
the classical regularity criterion gives $d_n\ne0$
for every $n\ge0$.
The recurrence formulas then give the stated equalities
\citep[Theorems~7.5 and~7.8]{C26}.

Conversely, suppose that all the stated conditions hold.
Since $d_n\ne0$, the equations
\[
 \nu_0=1,
 \qquad
 \nu_{n+1}
 =-\frac1{d_n}\sum_{k=0}^{n}\vartheta_{n,k}\nu_k
\]
determine a unique moment sequence.
Define $\mathbf u_*$ by these moments. It satisfies \eqref{eq:pearson-weak} on each monomial
and hence on $\mathcal P$. To prove regularity, observe that
$\widehat{C}_{n+1}=C_{n+1}\ne0$ at every index. The formulas for $\widehat{C}_{n+1}$,
together with $d_n\ne0$, give precisely the nonvanishing values required by the classical
regularity criterion, also in the differential specialisation. Thus $\mathbf u_*$ is regular
and has the predicted recurrence. It now has the same monic recurrence and the same value at
$1$ as $\mathbf u$. Uniqueness in Favard's theorem gives $\mathbf u_*=\mathbf u$.
\end{proof}

The equalities here are identities in $n$ and in any remaining parameters $\theta$. For
rational functions of $n$, clear denominators in each difference and write the numerator in
powers of $n$. For rational functions of the same $q^n$, write it in powers of $z=q^n$. The
two comparisons take the form
\[
 \begin{aligned}
 \sum_{k=0}^{M}f_k(\theta)n^k=0\text{ for all }n
      &\quad\Longleftrightarrow\quad f_0(\theta)=\cdots=f_M(\theta)=0,\\
 \sum_{k=0}^{L}h_k(\theta)z^k=0\text{ at }z=q^n\text{ for all }n
      &\quad\Longleftrightarrow\quad h_0(\theta)=\cdots=h_L(\theta)=0 .
 \end{aligned}
\]
The second equivalence uses the infinitely many distinct values of $q^n$. In either case
we retain the original denominator conditions and check any separately defined initial
entries. If the cleared numerator has degree at most $M$, exact agreement at $M+1$
distinct points suffices. At a root of unity the values $q^n$ repeat. The moment test
below also applies whenever the polynomial operators of a candidate are specified.

\subsection{The Pearson moment test}
\label{subsec:moments}

To test \eqref{eq:pearson-weak} we need two pieces of information. The recurrence supplies
the moments $\mu_k=\langle\mathbf u,x^k\rangle$, and the map and pair supply the polynomial
$\phi D(x^n)+\psi S(x^n)$ for each $n$. Pairing its coefficients with the moments gives the
value of the $n$th Pearson row. This calculation works for either kind of input and for an
unnormalised pair.

\begin{lemma}[Moments from the recurrence]\label{lem:moments-from-recurrence}
Consider an infinite orthogonal polynomial sequence
with recurrence \eqref{eq:TTRR}, or the complete finite
input \eqref{eq:finite-recurrence-input}.
Let $\mathbf u$ be its normalised orthogonality
functional, with $P_{N+1}\mathbf u=0$ in the finite case. Let $J$ be the tridiagonal Jacobi
matrix whose entries,
indexed from zero, are
\[
 J_{n,n}=B_n,\qquad
 J_{n,n+1}=1,\qquad
 J_{n+1,n}=C_{n+1},
\]
with all other entries zero.
For complete finite input, $J$ has size $N+1$;
for infinite input, it is infinite.
Then
\begin{equation}\label{eq:moment-from-recurrence}
 \mu_k=\langle\mathbf u,x^k\rangle
      =(J^k)_{0,0},
 \qquad k\ge0.
\end{equation}
\end{lemma}

\begin{proof}
Let $\mathbf P$ be the column of monic orthogonal polynomials and $\mathbf e_0$ the first
coordinate vector. On an infinite recurrence, $x\mathbf P=J\mathbf P$. On a complete finite
recurrence, the last row gives one extra term, $x\mathbf P=J\mathbf P+P_{N+1}\mathbf e_N$.
Multiplication by $x^k$ followed by application of $\mathbf u$ kills that term because
$P_{N+1}\mathbf u=0$. In both cases we therefore have
\[
 \langle\mathbf u,\mathbf P\rangle=\mathbf e_0,\qquad
 \langle\mathbf u,x^{k+1}\mathbf P\rangle=J\langle\mathbf u,x^k\mathbf P\rangle .
\]
The first identity is normalisation and orthogonality. Iteration of the second gives
$J^k\mathbf e_0$, whose first component is $\mu_k$ since $P_0=1$. All products used for a
fixed entry are finite sums, even on an infinite recurrence, since $J$ is tridiagonal.
\end{proof}

For example, $\mu_0=1$, $\mu_1=B_0$, $\mu_2=B_0^2+C_1$ and
$\mu_3=B_0^3+(2B_0+B_1)C_1$. Only a finite leading block of an infinite $J$ is
needed for any particular moment. For complete finite input the same matrix gives
moments of every order. Thus the moments need only be found once. What changes
from one candidate to the next is $\Theta_n=\phi D(x^n)+\psi S(x^n)$, the
polynomial whose coefficients we pair with them.

Two polynomials $\sigma,\pi$ determine all the $\Theta_n$. At $x=X(s)$ they are
$Y+Z$ and $YZ$, respectively. For ordinary maps,
$\sigma(x)=2(x+\beta)$ and $\pi(x)=(x-\beta)^2-\Delta/4$, with $\beta=\Delta=0$
in the differential case. For $q$-maps they are
\[
 \begin{aligned}
 \sigma(x)&=2\left(\mathrm{c}_3+\alpha_1(x-\mathrm{c}_3)\right),\\[7pt]
 \pi(x)&=x^2+2(\alpha_1-1)\mathrm{c}_3(x-\mathrm{c}_3)+4(\alpha_1^2-1)\Pi .
 \end{aligned}
\]
The identities for $Y+Z,YZ$ hold at roots of unity as well. For the normalised
alternating map we have $\sigma=0$ and $\pi=x^2$.
\begin{lemma}[Pearson rows from the map and moments]\label{lem:pearson-rows}
Let $\mathbf u$ have the moments of Lemma~\ref{lem:moments-from-recurrence}.
Fix one of the ordinary or $q$-maps above, including the normalised alternating
map or admissible root-of-unity maps, or take the differential case. Let
$\deg\phi\le2$, $\deg\psi\le1$. With $\sigma,\pi$ as above, define for $n\ge0$
\begin{equation}\label{eq:monomial-operators}
 \begin{aligned}
 G_0&=0,
 &G_1&=1,
 &G_{n+2}&=\sigma G_{n+1}-\pi G_n,\\[7pt]
 H_0&=2,
 &H_1&=\sigma,
 &H_{n+2}&=\sigma H_{n+1}-\pi H_n,
 \end{aligned}
\end{equation}
and put
\begin{equation}\label{eq:Pearson-rows}
 \Theta_n=\phi G_n+\frac{\psi H_n}{2},
 \qquad
 R_n=\sum_{k=0}^{n+1}[x^k]\Theta_n\,\mu_k,
\end{equation}
where $[x^k]p$ denotes the coefficient of $x^k$ in $p$.
Then
\[
 G_n=D(x^n),
 \qquad
 H_n=2S(x^n),
 \qquad
 R_n=\langle\mathbf u,\phi D(x^n)+\psi S(x^n)\rangle.
\]
Moreover, $\deg\Theta_n\le n+1$ and
\begin{equation}\label{eq:Pearson-polynomial-recurrence}
 \Theta_{n+2}=\sigma\Theta_{n+1}-\pi\Theta_n,
 \qquad
 \Theta_0=\psi,
 \qquad
 \Theta_1=\phi+\frac{\psi\sigma}{2}.
\end{equation}
\end{lemma}

\begin{proof}
For a nonconstant map let $x=X(s)$, $Y=Y(s)$ and $Z=Z(s)$. The two numbers $Y,Z$ are roots
of the same quadratic, $w^2-\sigma(x)w+\pi(x)=0$. Hence
\[
 w^{n+2}=\sigma(x)w^{n+1}-\pi(x)w^n,\qquad w=Y,\,Z .
\]
Adding the two identities gives the recurrence for $2S(x^n)$. Subtracting them and dividing
by $Y-Z$ gives the recurrence for $D(x^n)$ by \eqref{eq:DS}. Their initial values are
$D(1)=0$, $D(x)=1$, $2S(1)=2$ and $2S(x)=\sigma(x)$, exactly those of $G_n,H_n$.

The divided difference is polynomial:
\[
 \frac{Y^n-Z^n}{Y-Z}
 =\sum_{j=0}^{n-1}Y^{n-1-j}Z^j,
 \qquad n\ge1.
\]
Hence these identities also hold where $Y=Z$.
In the differential case, the recurrences give
$G_n=nx^{n-1}$ for $n\ge1$ and $H_n=2x^n$.

Since $\deg\sigma\le1$ and $\deg\pi\le2$,
induction gives $\deg G_n\le n-1$ for $n\ge1$
and $\deg H_n\le n$.
Consequently, $\deg\Theta_n\le n+1$.
Applying $\mathbf u$ to its monomial expansion
gives the formula for $R_n$.

Finally, multiply the recurrences for $G_n,H_n$
by $\phi,\psi/2$, respectively, and add them.
This gives \eqref{eq:Pearson-polynomial-recurrence}
and its initial values.
\end{proof}

For a normalised pair each row reads
\[
 R_n=d_n\mu_{n+1}+\sum_{k=0}^n\vartheta_{n,k}\mu_k .
\]
The recurrence already gives $\mu_{n+1}$, so evaluating $R_n$ involves no division by
$d_n$. For infinite input Pearson requires all these rows to vanish. For complete finite
input the recurrence for $\Theta_n$ determines how many rows suffice.

\begin{theorem}[Verification of Pearson]\label{thm:finite-test}
Let $\mathbf u$ be the normalised orthogonality functional of
Lemma~\ref{lem:moments-from-recurrence}. Fix a map as in Lemma~\ref{lem:pearson-rows}
and a pair $(\phi,\psi)\ne(0,0)$ with $\deg\phi\le2$, $\deg\psi\le1$.
Then $\mathbf u$ satisfies \eqref{eq:structural} if and only if every
$R_n$ in \eqref{eq:Pearson-rows} vanishes. For complete finite input
\eqref{eq:finite-recurrence-input} this is equivalent to
\begin{equation}\label{eq:finite-test}
 R_n=0,\qquad 0\le n\le2N+1.
\end{equation}
These rows use moments only through degree $2N+2$.
For infinite input, and for complete finite input with
$N\ge2$, these conditions are equivalent to classicality
with respect to $(X,\phi,\psi)$.
\end{theorem}

\begin{proof}
By Lemma~\ref{lem:pearson-rows}, $R_n$ is the value of the weak Pearson equation at $x^n$.
Necessity follows by testing on monomials. Conversely, for $p(x)=\sum_{n=0}^M a_nx^n$,
\[
 \langle\mathbf u,\phi Dp+\psi Sp\rangle=\sum_{n=0}^M a_nR_n.
\]
If all the rows vanish, \eqref{eq:pearson-weak} holds on $\mathcal P$, which is equivalent
to \eqref{eq:structural}.

For complete finite input let $J$ be the matrix of size $N+1$ from
Lemma~\ref{lem:moments-from-recurrence}. Its moment formula gives
$R_n=\mathbf e_0^{\mathsf T}\Theta_n(J)\mathbf e_0$. To use the second-order
recurrence for $\Theta_n$, keep two consecutive vectors together. Put
\[
 T=
 \begin{pmatrix}
  0&I\\
  -\pi(J)&\sigma(J)
 \end{pmatrix},
 \qquad
 \mathbf w_n=
 \begin{pmatrix}
  \Theta_n(J)\mathbf e_0\\
  \Theta_{n+1}(J)\mathbf e_0
 \end{pmatrix},
\]
where $I$ is the identity matrix of size $N+1$.
Thus $\mathbf w_{n+1}=T\mathbf w_n$ by \eqref{eq:Pearson-polynomial-recurrence}, and $R_n$
is the first coordinate of $\mathbf w_n=T^n\mathbf w_0$. The relevant dimension is $2(N+1)$
because we keep two consecutive vectors of length $N+1$. If
$\chi_T(z)=z^{2N+2}+\sum_{j=0}^{2N+1}a_jz^j$, Cayley--Hamilton gives $\chi_T(T)T^n\mathbf
w_0=0$. Its first coordinate reads
\[
 R_{n+2N+2}+\sum_{j=0}^{2N+1}a_jR_{n+j}=0,\qquad n\ge0.
\]
Starting with \eqref{eq:finite-test}, induction makes every later row zero. Since
$\deg\Theta_n\le n+1$, the last required row uses at most $\mu_{2N+2}$. The regularity
required for classicality is supplied by the input, through degree $N\ge2$ in the finite
case.
\end{proof}

A truncated moment system through degree $2N+2$ already appears in \citet[Theorem~7.1]{C26}.
Here the terminal relation fixes the later moments, and the theorem shows that the initial
rows decide Pearson for that particular functional. In practice the moments are computed
once from the input. For each proposed triple, Lemma~\ref{lem:pearson-rows}
gives its own list of rows. A single nonzero row excludes that triple. If the first
$2N+2$ rows vanish, Theorem~\ref{thm:finite-test} proves its Pearson equation on all
polynomials for the complete finite input.

Once reconstruction covers a class of maps, these tests decide whether any triple
in that class works. For infinite
regular input in the ordinary and non-root-of-unity $q$ classes, every classical triple has
all $d_k\ne0$. For complete finite input regular through degree $N$, the degree-local
regularity argument in \citet[proofs of Theorems~7.5 and~7.8]{C26} gives
$d_m=0\Longrightarrow m\ge N-1$. In particular, if $N\ge10$, a zero cannot enter the initial
ranges used in the two sections. For a shorter recurrence it may enter one of the
reconstruction equations. The next two remarks explain what can then be recovered from the
moment equations themselves.

\begin{remark}[Initial recovery through moments]\label{rem:moment-reconstruction}
For an ordinary map, take $\psi(x)=x+\psi_0$ and suppose $C_1C_2\ne0$. Starting with
$\psi_0=-B_0$ from $R_0=0$, solve each row before passing to the next: $R_1=0$ determines
$\phi_0$, $R_2=0$ gives $\phi_1$, and $R_3=0$ gives $\Delta$. In the following display,
$R_\ell$ is the expression obtained \emph{after} substituting the solutions of all preceding
rows. This order makes clear which divisions survive the calculation.

Writing $d_j=1+j\phi_2$, we obtain
\[
 \begin{aligned}
 R_1
 &=\phi_0+B_0\phi_1+\phi_2B_0^2+d_1C_1,\\[7pt]
 \frac{R_2}{C_1}
 &=2\phi_1+4\beta
   +\left(2\phi_2-1\right)B_0+d_2B_1,\\[7pt]
 \frac{2R_3}{C_1}
 &=\Delta-\left(B_0-B_1-4\beta\right)^2
   +16\beta B_1-4C_1+2d_3C_2,\\[7pt]
 \frac{R_4}{C_1C_2}
 &=16d_1\beta
   +d_4\left(B_2-B_0\right)
   -2d_1\left(B_1-B_0\right).
 \end{aligned}
\]
Solving the last equation for $\beta$ requires $d_1\ne0$. Substitution gives
\eqref{eq:quadratic-reconstructed-data}, now under the single nonzero condition
$C_1C_2d_1\ne0$. The $q$-map calculation gives \eqref{eq:q-reconstructed-data}
and \eqref{eq:q-recovered-product} under that same condition and the standing
assumptions on $q$. Thus for this initial recovery $d_2,d_3,d_4$ may vanish.
Later comparisons of divided recurrence formulas retain their own conditions.
If $d_1$ itself vanishes, the initial rows still give equations for the parameters.
\end{remark}

\begin{remark}[A matrix system for the Pearson pair]\label{rem:matrix-reconstruction}
Keep the map fixed and allow all five coefficients of the pair to vary. Since $G_n,H_n$
depend only on $X$, every Pearson row is linear in $\mathbf
a=(\phi_2,\phi_1,\phi_0,\psi_1,\psi_0)^{\mathsf T}$.

The coefficient row for $R_n$ is
\[
 \left(
 \langle\mathbf u,x^2G_n\rangle,\,
 \langle\mathbf u,xG_n\rangle,\,
 \langle\mathbf u,G_n\rangle,\,
 \frac{\langle\mathbf u,xH_n\rangle}{2},\,
 \frac{\langle\mathbf u,H_n\rangle}{2}
 \right).
\]
Collecting rows $0,\ldots,L$ gives the system $M_L(X)\mathbf a=0$. For complete
finite input we can take $L=2N+1$. Every nonzero solution is a Pearson pair for
the fixed map by Theorem~\ref{thm:finite-test}, and gives classicality when
$N\ge2$. For infinite input a solution must satisfy all the remaining rows as well.

When the map varies, the entries of this matrix are polynomial in $\beta,\Delta$
for ordinary maps and in $\alpha_1,\mathrm{c}_3,\Pi$ for $q$-maps. Hence the
equations for the map and pair together are no longer linear. Their construction,
however, uses no division by $d_m$. This makes them useful precisely when one of
the initial reconstruction formulas loses a branch. Section~\ref{subsec:small-example}
shows how a free parameter can be recovered in this way.
\end{remark}

\section{Algorithms and examples}\label{sec:procedure}

Starting with $B_n,C_n$, we solve the necessary equations of
Sections~\ref{sec:quadratic} and~\ref{sec:q-inverse} and keep every solution in
their stated ranges. The validity of the two algorithms then follows from
Theorems~\ref{thm:infinite-verification} and~\ref{thm:finite-test}.
The first tests a triple against the whole infinite recurrence. The second gives
a finite test for each triple on complete finite input.

\subsection{The algorithms}
For an infinite regular recurrence every classical triple has $d_m\ne0$ at every
index. Every such triple in the ordinary, differential and non-root-of-unity
$q$ classes therefore satisfies the initial equations. This is why the comparison
in Algorithm~\ref{alg:infinite} is exhaustive. A solution which passes gives a
Pearson equation for the input. If every solution fails, the whole class under
consideration is excluded.

\begin{algorithm}[htbp]
\caption{Reconstruction from an infinite recurrence}
\label{alg:infinite}
\begin{tcolorbox}[algobox]
\begin{algorithmic}[1]
\Require Exact expressions $B_n,C_n$ defining an infinite
regular recurrence \eqref{eq:TTRR}.
\Ensure A classical triple $(X,\phi,\psi)$ with its parameter conditions,
or exclusion of every triple in the stated classes.

\State For ordinary maps apply Lemma~\ref{lem:quadratic-parameters}. Use the first
informative $Q_{n}^{S}$ from Lemma~\ref{prop:quadratic-reconstruction}, starting with
\eqref{eq:quadratic-Q2}. For constant $B_n$ use the reduced $Q_{3}^{C}$ in
\eqref{eq:constantB-quadratic}. Keep every root.

\State For $q$-maps apply Lemma~\ref{lem:q-parameters}. Use
$\widehat{Q}_{3}^{S}=\widehat{Q}_{4}^{S}=0$, or $\widehat{Q}_{3}^{C}=\widehat{Q}_{4}^{C}=0$ for constant
$B_n$, cancelling the factor in \eqref{eq:q-constant-quadratic}. Keep every solution,
including any parameter family.

\State Recover the remaining parameters from
\eqref{eq:quadratic-reconstructed-data} or
\eqref{eq:q-reconstructed-data}--\eqref{eq:q-recovered-product}.
For $q$-maps, solve $t^2-2\alpha_1t+1=0$ and set $q=t^2$,
retaining the allowed half-step choices and maps.

\State Reject candidates with an inadmissible map or
with $d_m=0$ for some $m\ge0$.

\State For every remaining solution impose $B_n=\widehat{B}_n$ and
$C_{n+1}=\widehat{C}_{n+1}$ for every $n\ge0$, as in
Theorem~\ref{thm:infinite-verification}.

\State Return a triple satisfying the identities, with its parameter conditions.
If every solution is excluded, return \texttt{No classical triple in the stated classes}.

\end{algorithmic}
\end{tcolorbox}
\end{algorithm}

An informative ordinary equation leaves at most two values of $\phi_2$. With $q$ unknown
there can also be whole parameter families. Every further equation restricts this same
set. The last comparison is an identity in $n$ and the remaining parameters. With many
parameters a symbolic expansion can be lengthy, although a common factorisation can make
the equality clear by inspection. Section~\ref{sec:verification} gives the corresponding
coefficient test.

For complete finite input, regularity through degree $N$ excludes $d_m=0$ for
$m\le N-2$. The first usable sum equations up to $S_4$ require at most $d_1,\ldots,d_8$,
and the equations from $C_3,C_4$ use at most $d_1,\ldots,d_7$. Thus for $N\ge10$ the
initial systems cover every candidate in the stated classes. When an initial equation is
identically zero, its parameters remain free for the moment test. Algorithm~\ref{alg:finite} also
covers shorter input. Here the index of a division matters, as the following steps
make precise.

\begin{algorithm}[htbp]
\caption{Reconstruction from complete finite input}
\label{alg:finite}
\begin{tcolorbox}[algobox]
\begin{algorithmic}[1]
\Require Complete finite data
\eqref{eq:finite-recurrence-input}, with $N\ge2$.
\Ensure A classical triple $(X,\phi,\psi)$;
\texttt{No classical triple in the stated classes};
or \texttt{Inconclusive} when exceptional branches
remain outside the reconstruction.

\State Use Steps~1--3 of Algorithm~\ref{alg:infinite} at the available initial
indices, through $S_3$ or $C_3$ for ordinary maps and through $S_4$ or $C_4$ for
$q$-maps. Keep every solution, including any free parameters, and record the
divisors used.

\State Reject an inadmissible map and any candidate with $d_m=0$ for some
$0\le m\le N-2$. These possibilities are incompatible with the input.

\State A zero with $m\ge N-1$ is allowed. If an initial formula divides by that
$d_m$, set aside the whole branch $d_m=0$ for the moment equations. Also set aside a
branch if the required recurrence entries are unavailable. A later zero outside the
range used in reconstruction requires no change.

\State Compute $\mu_0,\ldots,\mu_{2N+2}$ once by Lemma~\ref{lem:moments-from-recurrence}.
For each candidate, form $R_0,\ldots,R_{2N+1}$ by Lemma~\ref{lem:pearson-rows}.
If the candidate contains free parameters, impose these equations on them.

\State By Theorem~\ref{thm:finite-test}, return a triple for which all $2N+2$ rows vanish.
If all branches have been covered and every triple has been excluded, return
\texttt{No classical triple in the stated classes}.

\State If no triple survives and a branch remains outside the initial equations,
return \texttt{Inconclusive} for that branch. Use the undivided rows of
Remarks~\ref{rem:moment-reconstruction} and~\ref{rem:matrix-reconstruction}
to examine it directly.
\end{algorithmic}
\end{tcolorbox}
\end{algorithm}

The exceptional outcome can arise only for $N<10$, and even then a short recurrence may
supply every coefficient and division that the calculation needs. The affine triple with
$d_n=1$ in Example~\ref{ex:inverse-PK} illustrates this. When an early zero is allowed,
the finite moment test is still exact. One may form the same rows with the missing
parameters left unknown and solve them together, as in Section~\ref{subsec:small-example}.

The first example recovers $q$ from an infinite recurrence. The second uses moments
to test a complete finite recurrence, including its middle entries. The third solves an
exceptional branch by hand. Two companion notebooks carry out the first two examples.
For alternating descriptions with a linear member of the pair, see \citet{CGI} and
\citet[Proposition~8.3]{C26}. Other roots of unity are outside the reconstruction
considered here.

\subsection{\texorpdfstring{An infinite recurrence with an unknown value of $q$}{An infinite recurrence with an unknown value of q}}
\label{subsec:unknown-q-example}

Suppose we are given $B_n=1+f((n-1)\tau)-f(n\tau)$ for $n\ge0$ and
$C_n=g((n-1)\tau)$ for $n\ge1$. Here $\tau=\operatorname{arcosh}(2113/65)$ and
\[
 \begin{aligned}
 f(u)&=\frac{33}{64}\tanh u+\frac1{2\cosh u},\\[7pt]
 g(u)&=\frac{\sinh u+2112/65}{\cosh(2u)+2113/65}
 \left(\left(92-\frac1{2\cosh^2u}\right)\sinh u+\frac{\sqrt{65}}8\right).
 \end{aligned}
\]
For $u=(n-1)\tau\ge0$ both factors of $g(u)$ are positive. Thus $C_n>0$ for every
$n\ge1$, so this is an infinite regular input for Algorithm~\ref{alg:infinite}.

\par\addvspace{8pt}
\paragraph{\bfseries Generating the candidates.}
We apply Section~\ref{sec:q-inverse}, keeping $q$
unknown. For ordinary maps, the polynomials $Q_{3}^{S},Q_{4}^{S}$
of Section~\ref{sec:quadratic} have greatest common divisor
one, so no ordinary candidate survives.

In the sum of $B_0,\ldots,B_n$, consecutive values of $f$ cancel. This gives
$S_n=n+1/2-f(n\tau)$, and the five quantities needed for the initial recovery are
\[
 \begin{aligned}
 B_0&=0,\qquad S_1=\frac{2048}{2113}, & S_2&=\frac{17709056}{8925313},\\[7pt]
 C_1&=\frac{4\sqrt{65}}{33}, & C_2&=g(\tau).
 \end{aligned}
\]

Lemma~\ref{lem:q-parameters} expresses the
other parameters in terms of $\phi_2,\alpha_1$.
For this input, its formulas become
\[
 \begin{aligned}
 \psi_0&=0,\\
 \mathrm{c}_3
 &=\frac{d_4S_2-\gamma_3d_2S_1}
 {8\alpha_1\left(\alpha_1^2-1\right)d_1},\\
 \phi_1
 &=\frac{
 2\left(\alpha_1^2-1\right)\mathrm{c}_3-d_2S_1
 }{2\alpha_1},
 \qquad
 \phi_0=-d_1C_1,\\
 \Pi
 &=\frac{\left(S_1-2\mathrm{c}_3\right)^2}
 {16\alpha_1^2}
 +\frac{
 2d_3C_2-\alpha_1\left(S_1^2+4C_1\right)
 }{16\alpha_1\left(\alpha_1^2-1\right)}.
 \end{aligned}
\]
Here $d_n=\phi_2\gamma_n+\alpha_n$. For each $(\phi_2,\alpha_1)$ the other entries of the
triple are now fixed. The next two sums, $S_3$ and $S_4$, restrict that pair.
Put $v=\alpha_1^2$. Their theoretical expressions give
\[
 \begin{aligned}
 d_6\left(4\mathrm{c}_3-S_3\right)
 &=4\alpha_1(2v-1)
 \left(
 (4v-1)\left(2\phi_2\mathrm{c}_3+\phi_1\right)
 +\alpha_1(4v-3)\mathrm{c}_3
 \right),\\
 d_8\left(5\mathrm{c}_3-S_4\right)
 &=(16v^2-12v+1)
 \left(
 4\alpha_1(2v-1)
 \left(2\phi_2\mathrm{c}_3+\phi_1\right)
 +(8v^2-8v+1)\mathrm{c}_3
 \right).
 \end{aligned}
\]
Substituting $\mathrm{c}_3,\phi_1$ and clearing the indicated denominators gives
$\widehat{Q}_{3}^{S}(\phi_2,\alpha_1)=\widehat{Q}_{4}^{S}(\phi_2,\alpha_1)=0$.
All the quantities entering these equations have been obtained from the recurrence.

To see what the two sums determine, put $y=\phi_2/\alpha_1$ and retain
$v=\alpha_1^2$. The two polynomials in $y$ obtained by setting
\[
 L_n(y,v)=\frac{\widehat{Q}_{n}^{S}(\alpha_1y,\alpha_1)}
                 {8\alpha_1^3(\alpha_1^2-1)},\qquad n=3,4,
\]
are quadratic. Their resultant is a nonzero constant times
$v(v-1/4)H_6(v)$, with $\deg H_6=6$. The values $v=0$ and $v=1/4$ both give roots of unity. Each
of the six remaining roots is simple and determines a unique $y$ by a linear
combination of $L_3$ and $L_4$. For $\alpha_1=\sqrt v$, the corresponding pairs
$(v,\phi_2)$ have approximate values
\[
 \begin{gathered}
 (0.060230674,-1.631137369),\qquad
 (0.430242327,-0.106950235),\\
 (0.802784579,0.256598126),\\
 (0.353368319\pm0.317730438\,i,\,
  -0.026511150\pm0.486413614\,i),\\
 (16.753846154,0).
 \end{gathered}
\]
Over each root the initial formulas supply $\mathrm{c}_3,\Pi,\phi_1,\phi_0,\psi_0$,
and $q^2-(4v-2)q+1=0$ gives the two reciprocal possibilities for $q$. We retain
both signs of $(\alpha_1,\phi_2)$. This accounts for all the solutions of the
two initial equations.

\par\addvspace{8pt}
\paragraph{\bfseries Checking the candidates.}
The sum $S_5$ distinguishes the six roots before we compare the full recurrence. At each root the factors
$d_1,\ldots,d_{10}$ are nonzero. The factor of $H_6$ that survives this additional equation is $v-1089/65$. Thus $\phi_2=0$, and taking $\alpha_1=33/\sqrt{65}$
gives $\mathrm{c}_3=1$, $\Pi=46$, $\phi_1=\psi_0=0$ and $\phi_0=-4$.
The two possibilities to test are $q=65$ and $q=1/65$. Only the product of the
exponential coefficients is determined, so we may choose $X(s)=q^s+46q^{-s}+1$.

For the full recurrence comparison, $e^\tau=65$ writes the input as rational
functions \texttt{bInput} and \texttt{cInput} of $z=65^n$. For the reciprocal choice
we use the same functions at $1/z$. In Listing~\ref{lst:recurrence-check},
\texttt{CheckRecurrence} takes these functions, the candidate map, the coefficients
$(\phi_2,\phi_1,\phi_0,\psi_0)$ and the comparison variable. It checks $B_0,C_1$
separately and then checks that the two general recurrence differences have zero
numerators. Both calls give \texttt{True}.

\begin{lstlisting}[style=notebook,float=htbp,caption={Comparing the full recurrence for the two values of $q$.},label={lst:recurrence-check}]
goodMap = <|"Type" -> "qQuadratic", "t" -> Sqrt[65],
  "c3" -> 1, "Pi" -> 46|>;
reciprocalMap = <|"Type" -> "qQuadratic", "t" -> 1/Sqrt[65],
  "c3" -> 1, "Pi" -> 46|>;
bReversed[z_] := bInput[1/z];
cReversed[z_] := cInput[1/z];
{CheckRecurrence[bInput, cInput, goodMap, {0, 0, -4, 0}, z],
 CheckRecurrence[bReversed, cReversed, reciprocalMap,
   {0, 0, -4, 0}, z]}
\end{lstlisting}

Both identities hold for every $n$ in the required ranges. Thus the functional is
classical for
\[
 X(s)=65^s+46\,65^{-s}+1,\qquad \phi(x)=-4,\qquad \psi(x)=x.
\]
The reciprocal value gives the same recurrence. For the positive half-step,
$d_n=(65^{n/2}+65^{-n/2})/2>0$. Reversing the sign of the half-step multiplies $d_n$
by $(-1)^n$ and gives $\phi=4$. These exhaust the choices of $q$ and half-step in
the stated class. Since $\Pi=46$, every surviving map is genuinely $q$-quadratic.
The ordinary equations have already excluded quadratic, affine and differential
descriptions. In Appendix~\ref{app:limits} we recover the two values of $q$ from
$B_n$ alone.

\subsection{Finite para--Racah: checking Pearson through moments}

Take the complete para--Racah recurrence of \citet{LVZ16} with $N=20$, $a=1$, $c=4/3$
and $\alpha=1/3$. Its coefficients are $B_n=\mathcal A_n+\mathcal C_n-1$ and
$C_n=\mathcal A_{n-1}\mathcal C_n$, where
\[
 \mathcal A_n=
 \frac{(3n+7)(3n-28)(n-20)}{18(2n-19)},
 \qquad
 \mathcal C_n=
 \frac{n(3n-32)(3n-67)}{18(2n-21)},
\]
except at $n=10$, where $\mathcal A_{10}=-740/27$ and $\mathcal C_{10}=-1480/27$.
The factors $\mathcal A_0,\ldots,\mathcal A_{19}$ and $\mathcal C_1,\ldots,\mathcal C_{20}$
are negative. Hence $C_1,\ldots,C_{20}>0$, and $\mathcal A_{20}=0$ gives the endpoint
$C_{21}=0$. This is complete finite input, regular through degree $20$.

\par\addvspace{8pt}
\paragraph{\bfseries Generating the candidates.}
We follow Examples~\ref{ex:inverse-PR-data} and~\ref{ex:inverse-PR}, this time with even
$N$. The entries used to start the calculation are
\[
 \begin{aligned}
 B_0&=-\frac{2131}{171}, & B_1&=-\frac{63808}{2907}, & B_2&=-\frac{23281}{765},\\[7pt]
 C_1&=\frac{1818880}{29241}, & C_2&=\frac{3766750}{23409}.
 \end{aligned}
\]

Lemma~\ref{lem:quadratic-parameters} expresses the
parameters in terms of $\phi_2$.
The equation obtained from $S_3$ then becomes
\[
 \frac4{188955}(19\phi_2+1)(283113\phi_2+142)=0.
\]
Both roots, $-1/19$ and $-142/283113$, have $d_1,\ldots,d_6\ne0$. Substituting either gives
a triple with rational coefficients. For the first root $\beta=-1/4$ and $\Delta=0$, hence
\[
 X(s)=-s^2,\qquad \phi(x)=\frac{-9x^2+587x-1364}{171},\qquad
 \psi(x)=x+\frac{2131}{171}.
\]
For this triple $d_n=1-n/19$. Its zero at $n=19$ is allowed and occurs beyond the
indices used to obtain the candidates. At the middle of the recurrence the divided
formula no longer determines both entries, so we turn to the moments of the complete
input. These retain the chosen mass $\alpha=1/3$.

\par\addvspace{8pt}
\paragraph{\bfseries Checking the candidates.}
For $N=20$, Theorem~\ref{thm:finite-test} asks for $R_0,\ldots,R_{41}$, using
$\mu_0,\ldots,\mu_{42}$. We compute the moments once for both candidates. Starting with
the first coordinate vector, \texttt{RecurrenceMoments} multiplies by $J^{\mathsf T}$
and takes the first coordinate at each step. This gives the same first diagonal entry
of each power as in Lemma~\ref{lem:moments-from-recurrence}. For instance,
$\mu_1=B_0=-2131/171$ and $\mu_2=B_0^2+C_1=334739/1539$.

The candidate enters only in forming the rows. For $X(s)=-s^2$ we have
$\sigma(x)=2(x-1/4)$ and $\pi(x)=(x+1/4)^2$. Starting with $\Theta_0=\psi$ and
$\Theta_1=\phi+\psi\sigma/2$, the recursion in Lemma~\ref{lem:pearson-rows} gives
each polynomial to be paired with the moments. Listing~\ref{lst:finite-pearson} uses
the same list \texttt{moments} for both triples. The lists \texttt{candidatePhis}
and \texttt{candidatePsis} contain the reconstructed polynomials.
\texttt{PearsonRows} returns the rows in order, starting with $R_0$.

\begin{lstlisting}[style=notebook,float=htbp,caption={Moments and Pearson rows for the two finite triples.},label={lst:finite-pearson}]
RecurrenceMoments[b_List, c_List, kMax_Integer] := Module[
  {v = UnitVector[Length[b], 1], moments = {1}},
  Do[v = Join[{0}, Most[v]] + b*v + Join[c*Rest[v], {0}];
     AppendTo[moments, First[v]], {k, 1, kMax}];
  moments];
moments = RecurrenceMoments[bData, cData, 42];
rows = Table[
  PearsonRows[moments, candidateMaps[[i]], candidatePhis[[i]],
    candidatePsis[[i]], x, 41], {i, 1, 2}];
\end{lstlisting}

All $42$ rows vanish for $\phi_2=-1/19$, including $R_{19}$. For
$\phi_2=-142/283113$, the first nonzero row is $R_5$. Theorem~\ref{thm:finite-test} therefore proves Pearson on every polynomial for the
triple with $X(s)=-s^2$, including the contributions of the middle entries to the
moments. Since both roots of the necessary equation have been tested, its
ordinary operator parameters and its normalised pair are unique. In particular there
is no affine or differential description.

\subsection{\texorpdfstring{A small finite example with $d_1=0$}{A small finite example with d1 = 0}}
\label{subsec:small-example}

A complete recurrence with $N=2$ already determines its functional, although it
can admit a continuum of Pearson descriptions. We use the rows of
Remarks~\ref{rem:moment-reconstruction} and~\ref{rem:matrix-reconstruction}
to find all ordinary descriptions of the following example.

Take the complete finite input $N=2$,
\[
 B_0=0,\qquad B_1=2,\qquad B_2=0,
 \qquad C_1=C_2=\frac{35}{2},\qquad C_3=0.
\]
The first polynomials are $P_0=1$, $P_1=x$ and $P_2=x^2-2x-35/2$.
The terminal polynomial is $P_3=x(x+5)(x-7)$. Since $C_1,C_2>0$, the functional
is positive and regular through degree two, with $P_3\mathbf u=0$. We seek an
ordinary map and a normalised pair \eqref{eq:normalised-pair}.

For these data the expression for $\beta$ in Lemma~\ref{lem:quadratic-parameters}
is $4(1+\phi_2)/(16(1+\phi_2))$. It gives $\beta=1/4$ if $d_1=1+\phi_2\ne0$.
When $\phi_2=-1$ the division loses the equation, and there is no $B_3$ from which
to form a later sum. Both possibilities can be studied together by keeping
$\beta,\Delta$ in the moment equations.

Lemma~\ref{lem:moments-from-recurrence} gives
\[
 (\mu_0,\ldots,\mu_6)=
 \left(1,0,\frac{35}{2},35,
       \frac{1365}{2},2590,\frac{58135}{2}\right).
\]
Using $\sigma(x)=2(x+\beta)$ and $\pi(x)=(x-\beta)^2-\Delta/4$, these seven moments
give the six equations $M_5(\beta,\Delta)(\phi_2,\phi_1,\phi_0,1,\psi_0)^{\mathsf T}=0$.
For fixed $\beta,\Delta$ the system is linear in the pair. Substituting the
solution of each row in the next, the first four equations read
\[
 \begin{aligned}
 R_0&=\psi_0=0,\qquad
 R_1=\phi_0+\frac{35}{2}(1+\phi_2)=0,\\
 R_2&=35\left(\phi_1+2\beta+2\phi_2+1\right)=0,\\
 R_3&=\frac{35}{4}
 \left(\Delta-16\beta^2+16\beta-39+105\phi_2\right)=0.
 \end{aligned}
\]
They give $\psi_0=0$, $\phi_0=-35(1+\phi_2)/2$, $\phi_1=-2\beta-2\phi_2-1$ and
$\Delta=16\beta^2-16\beta+39-105\phi_2$. With those values the last two rows factor:
\[
 \begin{aligned}
 R_4&=1225(1+\phi_2)(4\beta-1),\\
 R_5&=\frac{1225}{4}(1+\phi_2)
       \left(112\beta^2+20\beta-105\phi_2-12\right).
 \end{aligned}
\]

Both rows have the factor $1+\phi_2$. At $\phi_2=-1$ they vanish for every $\beta$,
and the remaining parameters give
\[
 \Delta=16\beta^2-16\beta+144,\qquad
 \phi(x)=-x^2+(1-2\beta)x,\qquad \psi(x)=x.
\]
For $\beta\ne0$ we may take $X_\beta(s)=4\beta s^2-\Delta/(16\beta)$. For instance,
$\beta=1$ gives $X(s)=4s^2-9$ and $\phi(x)=-x^2-x$. The value $\beta=0$ gives the
affine map $X(s)=12s$. Throughout this branch $d_1=0$ and all six rows vanish.
If $\phi_2\ne-1$, the equations $R_4=R_5=0$ give successively $\beta=1/4$ and
$\phi_2=0$. There is then one further triple,
\[
 X(s)=s^2-9,\qquad \phi(x)=-\frac{3x+35}{2},\qquad \psi(x)=x .
\]
By Theorem~\ref{thm:finite-test} these are all the normalised ordinary descriptions
of the recurrence. Dividing by $d_1$ would have preserved the isolated solution and
lost the one-parameter family. The six moment equations recover both.

\section{Applications to orthogonal polynomials from the recent literature}
\label{sec:applications}

The preceding examples were chosen to illustrate the reconstruction. We now start with
recurrences that arose for other reasons and ask the same question about each one. The
Mellin transform of \citet[Theorem~4.1]{HL26} and the Kratzer scattering problem of
\citet[Eq.~(24)]{AI23} both give affine maps with imaginary steps. For Alhaidari's first
family \citep{Al19}, three particular polynomial bases had been tested by \citet[Example~5
and Remark~8]{Tch19}. The decay in the monic recurrence of \citet[Section~2]{VA19} lets us
exclude whole classes of maps. The continued fraction of \citet[Eq.~(3) and
Appendix~A.3]{BC25} and the original and switched recurrences of \citet[Sections~4--5]{LO25}
illustrate a different point: the answer can change within one family as its parameters
vary.

To treat whole parameter ranges we use the limits in Appendix~\ref{app:limits}
and the positions of the poles of $B_n,C_n$. The ordinary
class includes quadratic, affine and differential descriptions, and we take $q$ outside the
roots of unity throughout this section. We give the alternating description separately where
it applies. For the symmetric examples its parent sequence is recovered directly from $C_n$
by \citet[Proposition~1.3]{CGI}.

\subsection{A recurrence from Mellin transforms}
\label{subsec:mellin-application}

Hindmarsh and Lettington consider several polynomial sequences.
We take the related sequence $r_n(\lambda,x)=q_n^\perp(\lambda-2n,x)$
of \citet[Theorem~4.1]{HL26}. In monic form its recurrence is
\begin{equation}\label{eq:mellin-input}
 B_n=0,\qquad
 C_n=\frac{n(n-\lambda)(2n-1)(2n-2\lambda-1)}
 {(4n-2\lambda-3)(4n-2\lambda+1)}.
\end{equation}
The factor $4n-2\lambda+1$ comes from the quotient
$a_{n-1}c_n/(b_nb_{n-1})$ in \citet[Eq.~(4.2)]{HL26}.
The published positive range is
$\lambda<1$, $\lambda\ne1/2$.

Since $B_n=0$, \eqref{eq:constantB-data} gives
$\beta=\phi_1=\psi_0=0$. Equation~\eqref{eq:constantB-quadratic},
obtained from $C_3$, has the
factor $(3-2\lambda)\phi_2-2$. Taking this root gives
$\Delta=-4$ and the triple
\begin{equation}\label{eq:mellin-triple}
 X(s)=2is,\qquad
 \phi(x)=\frac{2x^2+\lambda-1}{3-2\lambda},\qquad \psi(x)=x.
\end{equation}
Substitution in the ordinary recurrence formulas gives
\eqref{eq:mellin-input} for every index, with
$d_n=1+2n/(3-2\lambda)>0$. At $\lambda=0$ the other root,
$\phi_2=-1/26$, fails at $C_4$. The same triple
\eqref{eq:mellin-triple} also works for the limiting monic
recurrence at $\lambda=1/2$, where cancellation gives
$C_1=1/8$ and $C_n=(2n-1)^2/16$ for $n\ge2$.
The step $2i$ belongs to the difference operator acting on
polynomials orthogonal on the real line.

For a $q$-map, $1/C_n$ would be rational in $q^n$. Since $1/C_n\sim4/n^2$,
this function would be nonconstant and tend to zero. By Lemma~\ref{lem:limits-ratio},
convergence would be exponential for $|q|\ne1$ and impossible for $|q|=1$.
This excludes both possibilities.
Finally, $B_n=0$ makes the functional symmetric: $\langle\mathbf u,xp(x^2)\rangle=0$ for
every $p\in\mathcal P$. The alternating criterion of \citet[Proposition~8.3]{C26} therefore
gives
\begin{equation}\label{eq:apps-alternating}
 X(s)=e^{\pi i s},\qquad \phi(x)=0,\qquad \psi(x)=x .
\end{equation}
Thus the Mellin recurrence has both an affine and an alternating description throughout
$\lambda<1$, with the value at $\lambda=1/2$ understood by passage to the limit.

\subsection{Alhaidari's first infinite family}
\label{subsec:alhaidari-application}

For the first family of \citet{Al19}, write $h=\mu+\nu$,
$L_n=2n+h$ and $F_n=(L_n+1)^2/4+\alpha$. The monic recurrence
of \citet[Section~2]{VA19} has coefficients
\begin{equation}\label{eq:alhaidari-input}
 \begin{aligned}
 B_n&=\frac{1}{\sin\theta\,F_n}
 \left(\cos\theta+\frac{\mu^2-\nu^2}{L_n(L_n+2)}\right),\\[7pt]
 C_n&=\frac{4n(n+\mu)(n+\nu)(n+h)}
 {\sin^2\theta\,F_nF_{n-1}L_n^2(L_n^2-1)}.
 \end{aligned}
\end{equation}
Assume the recurrence is infinite and regular, with
$\sin\theta\ne0$. In $B_0$ the inner fraction is read as
$(\mu-\nu)/(h+2)$ after cancellation, in particular at $h=0$.
Tcheutia tested three particular bases in
\citet[Example~5 and Remark~8]{Tch19}. To test the full classes,
we use
\begin{equation}\label{eq:alhaidari-growth}
 B_n=O(n^{-2}),\qquad C_n\sim\frac{1}{4\sin^2\theta\,n^4}.
\end{equation}
Since $B_n/n^2\to0$, Proposition~\ref{prop:limits-ordinary} gives
$\beta=0$ whether $\phi_2$ vanishes or not. With this value,
\eqref{eq:Cn-quadratic} gives either a polynomial in $n$
if $\phi_2=0$, or a quotient with denominator of degree four
and nonzero numerator divisible by $n d_{n-2}$ if $\phi_2\ne0$.
Neither can decay as $n^{-4}$. By Lemma~\ref{lem:limits-ratio},
the same decay excludes the $q$-class.

When $\mu=\nu$ and $\theta=\pi/2$, every $B_n$ vanishes, and
\eqref{eq:apps-alternating} works for every $\alpha$ for which
the recurrence is regular. In the usual range
$\mu,\nu>-1$, $0<\theta<\pi$, these are exactly the parameters
that admit an alternating description with linear $\psi$.
Indeed, such a description requires $B_n=b+(-1)^n\tau$.
Since $B_n\to0$, both constants vanish. The formula for $B_n$
then gives $\cos\theta=0$, and $B_0=0$ gives $\mu=\nu$.
Thus these symmetric members are classical for the alternating
map even though the decay in \eqref{eq:alhaidari-growth}
excludes every ordinary and $q$-map.

\subsection{A recurrence from continued fractions}

For the recurrence of \citet[Eq.~(3) and Appendix~A.3]{BC25}, put $u=a(a+2)$.
In our convention,
\[
 \begin{aligned}
 B_n&=-2(n+1)^2+u-\frac{u^2}{(2n-u)(2n+2-u)},\\[7pt]
 C_n&=\frac{n^2(n^2+2n-u)\left((2n-u)^2-4\right)}{(2n-u)^2}.
 \end{aligned}
\]
Take $-2<a<0$, so that $-1\le u<0$ and $C_n>0$.
Here $B_n$ alone determines which value of $a$ can give
ordinary classicality. If $\phi_2=0$, the predicted $B_n$
is a polynomial,
whereas the input has two poles. If $\phi_2\ne0$, then
$B_n=-2n^2-4n+O(1)$ gives $\beta=1$ and $\phi_2=1/3$ by
Proposition~\ref{prop:limits-ordinary}.
The predicted poles can then occur only at $-1/2$ and $-3/2$.
The input poles are $u/2$ and $u/2-1$, so $u=-1$, or $a=-1$.
At this value the reconstruction gives
\[
 X(s)=4s^2-\frac94,\qquad
 \phi(x)=\frac{x^2}{3}+5x+10,\qquad
 \psi(x)=x+\frac{10}{3}.
\]
This triple reproduces both recurrence coefficients for every
$n$ in their respective ranges.

No $q$-map gives this recurrence, since $B_n\sim-2n^2$.
An alternating pair would give a nonzero vector in the kernel of
$M=(\mu_{2i+j})_{i,j=0}^2$ by \citet[Proposition~8.3]{C26}.
The moments through degree six give $\det M<0$ for $-1\le u<0$.
Thus, throughout $-2<a<0$, classicality in the classes considered
here occurs exactly at $a=-1$, for the quadratic map above.

\subsection{The Kratzer scattering problem}
\label{subsec:kratzer-application}

The physical recurrence in \citet[Eq.~(24)]{AI23} belongs to
the four-parameter family of \citet[Appendix~B, Eq.~(B2)]{AI23},
whose monic coefficients are
\[
 B_n=0,\qquad
 C_n=\frac{n(n+b-1)(n+\rho)(n+\sigma)}{(n+a)(n+a-1)}.
\]
Take $a,b>0$ and $\rho,\sigma>-1$. The physical parameters
are $a=\nu+1$, $b=2\nu+2$, $\rho=1$, $\sigma=2\nu$.
For every $\nu>0$ the full recurrence is classical for
\[
 X(s)=4is,\qquad
 \phi(x)=\frac{x^2-8(2\nu+1)}{2\nu+3},\qquad \psi(x)=x.
\]

For the full family, $B_n=0$ forces $\beta=0$. If
$\phi_2\ne0$, put $g=1/\phi_2$. Since $C_n/n^2\to1$,
\eqref{eq:limits-affine} gives $\Delta=-16$. Clearing denominators in
$\widehat{C}_n=C_n$ gives $(b-1)+\rho+\sigma=g+2a-3$.
The other two elementary symmetric sums enter linearly, with a minor
$8a^2(a+1)(2a+1-g)$. Solving gives the following possibilities
up to permutation of $(b-1,\rho,\sigma)$.

\begin{enumerate}[label=\textup{(\roman*)},leftmargin=2em]
\item If the three entries are $(2a-1,v,2a-1-v)$, with
  $-1<v<2a$, one may take
  \[
   X(s)=4is,\qquad
   \phi(x)=\frac{x^2-4(v+1)(2a-v)}{2a+1},\qquad \psi(x)=x.
  \]
  This is the case $g=2a+1$ and includes the physical
  recurrence with $v=1$.
\item If the entries are $(a,a-1,v)$, with $v>-1$, the
  denominator cancels and $C_n=n(n+v)$. Two ordinary
  descriptions work, both with $\psi(x)=x$.
  \[
  \begin{aligned}
  X(s)&=2is, &\phi(x)&=-(v+1),\\[7pt]
  X(s)&=4is, &\phi(x)&=\frac{x^2-(v+1)(v+3)}{v+2}.
  \end{aligned}
  \]
  Conversely, the branch $\phi_2=0$ forces $\Delta=-4$
  and this same cancellation.
\end{enumerate}
Each displayed triple reproduces the full recurrence. Thus the
two parameter sets exhaust ordinary classicality in the stated
region. No member belongs to the $q$-class, by its quadratic
growth. Every member, including those outside the two sets, is
classical for the alternating triple \eqref{eq:apps-alternating},
since $B_n=0$ throughout.

\subsection{Power-associated and switched recurrences}

\citet[Sections~4--5]{LO25} compare two
recurrences obtained by interchanging $a_n$ and $c_n$, where
$c_n=n^\sigma/(2n^\sigma+\rho)$ and $a_n=1-c_n$ for $n\ge1$.
Take $\rho>-1$ if $\sigma\ge0$, and $\rho\ge0$ if $\sigma<0$.
Both have $B_n=0$. In monic form,
\[
 \begin{aligned}
 C_1&=c_1, &\qquad C_n&=c_na_{n-1}, &\qquad n&\ge2,\\
 C'_1&=a_1, & C'_n&=a_nc_{n-1}, & n&\ge2.
 \end{aligned}
\]
When $\sigma=1$, the original recurrence satisfies the
differential Pearson equation with
\[
 \phi(x)=\frac{x^2-1}{\rho+1},\qquad \psi(x)=x.
\]
When $\rho=0$, the two recurrences coincide for every
$\sigma$ and the differential pair is $(x^2-1,x)$.
These are the two reductions already recognised in \citet{LO25}.

To see why there are no other ordinary cases, suppose first that
$\rho\ne0$ and $\sigma>0$. Both tails tend to $1/4$. For an
ordinary candidate this forces $\Delta=0$, and the tail must be
\[
 \widehat{C}_n=\frac{n(n+g-2)}{(2n+g-3)(2n+g-1)},
 \qquad g=1/\phi_2.
\]
Its first correction to $1/4$ has order $n^{-2}$ unless the
tail is exactly constant. The input corrections have order
$n^{-2\sigma}$ for $0<\sigma<1$ and $n^{-\sigma-1}$ for
$\sigma>1$. At $\sigma=1$, matching the two poles of the
switched tail forces $g=\rho+1$, but then the two numerators
differ by $\rho$. For $\sigma<0$ and $\rho>0$, both tails
instead tend to zero as $n^\sigma/\rho$, which the regular
ordinary formula with $B_n=0$ does not allow. At $\sigma=0$, both tails have the constant value
$K=(\rho+1)/(\rho+2)^2$. The ratios $C_1/K$ and $C'_1/K$ are
$(\rho+2)/(\rho+1)$ and $\rho+2$, respectively. An ordinary
constant tail requires this ratio to be $1$ or $2$, which leaves
only $\rho=0$ in the stated range.

The same restriction holds for a $q$-classical recurrence with
$B_n=0$ and $C_n=K\ne0$ for $n\ge2$. Indeed, substituting
$C_n=C_2=K$ in \eqref{eq:q-constant-cubic} gives a Laurent
polynomial in $z=t^n$, where $t^2=q$. It vanishes at the
infinitely many distinct points $t^n$ with $n\ge3$, so it also
vanishes at $z=t$. This gives
\[
 2\alpha_1d_{-1}d_1(K-C_1)=0,\qquad d_{-1}=\alpha_1-\phi_2.
\]
If $C_1\ne K$, then $\phi_2=\alpha_1$ since $\alpha_1d_1\ne0$.
With $C_2=C_3=K$, \eqref{eq:q-constant-quadratic} now gives
$2\alpha_1\gamma_3(C_1-2K)=0$. Thus $C_1=K$ or $C_1=2K$.

Whenever $C_n$ or $C'_n$ is not eventually constant, its rate of
convergence excludes the $q$-class by Lemma~\ref{lem:limits-ratio}. At $\sigma=1$, the numerators of
$C_n-1/4$ and $C'_n-1/4$ over the common denominator $4(2n+\rho)(2n+\rho-2)$ are
$\rho(2-\rho)$ and $-\rho(\rho+2)$,
respectively. The remaining tails all have $K=1/4$.
At $\rho=0$, both recurrences have $C_1=1/2$.
At $(\sigma,\rho)=(1,2)$ the original recurrence has $C_1=1/4$.
Both possibilities are realised on $X(s)=(4^s+4^{-s})/2$
with $t=2$, $q=4$ and $\psi(x)=x$. The required $\phi$ is
\[
 \begin{aligned}
 \phi(x)&=\tfrac54(x^2-1), &\qquad C_1&=1/2,\\
 \phi(x)&=\tfrac{65}{84}x^2-\tfrac{85}{168}, & C_1&=1/4 .
 \end{aligned}
\]

Writing $z=2^n$ gives $d_n=(4z-z^{-1})/3$ and
$d_n=(64z-z^{-1})/63$, respectively, both nonzero for $n\ge0$.
In each case $e_n=0$, and \eqref{eq:Bn-qquadratic}--\eqref{eq:q-initial}
give the stated $C_1$, $\widehat{B}_n=0$ for $n\ge0$, and
$\widehat{C}_n=1/4$ for $n\ge2$.

The original recurrence has an ordinary classical description exactly
when $\sigma=1$ or $\rho=0$, and a $q$-classical description exactly
when $\rho=0$ or $(\sigma,\rho)=(1,2)$. For the switched recurrence, each class
occurs exactly when $\rho=0$. Both recurrences admit the alternating
triple \eqref{eq:apps-alternating} throughout the stated range.

\section{Conclusions}\label{sec:conclusions}

The inverse problem begins with a recurrence and asks for an equation. Sections~\ref{sec:quadratic} and~\ref{sec:q-inverse} make the elimination
explicit. The first five coefficients give the parameters of the map and pair in terms of
$\phi_2$ and, for $q$-maps, $\alpha_1$. Later sums or recurrence coefficients
restrict those unknowns. Section~\ref{sec:verification} supplies the other half of the
argument. Agreement of the full recurrence decides an infinite candidate, and at most
$2N+2$ Pearson rows decide a candidate for complete finite input. Together these
results give the algorithms of Section~\ref{sec:procedure}. Every infinite regular
classical triple in the stated classes enters the comparison. For $N\ge10$ the
finite input already covers the initial equations. At smaller sizes a division may
lose a branch, as it does in Section~\ref{subsec:small-example}, where the same
moment equations recover a whole family of triples.

Table~\ref{tab:method-comparison} shows how the choice of input affects the
conclusion. A method supplied with an operator or a value of $q$ can test it. A
failure on that input leaves open every other choice. Starting with $B_n,C_n$
alone allows the step, the product of the exponential coefficients and $q$ itself
to be recovered where they occur. The formulas give the elimination explicitly,
down to the divisions that matter for finite input. Once a Pearson equation has
been found, it also leads back to the usual orthogonality data.
Along a discrete progression the Pearson relation gives the ratio of adjacent
weights wherever the interior factors are nonzero. When a finite support has several
such components, the input functional also fixes their relative masses.
For complete finite input with simple nodes, the support consists of the zeros $x_j$
of $P_{N+1}$. Its weights are obtained directly by applying the functional to the
interpolation polynomials:
\[
 \omega_j=\left\langle\mathbf u,
       \frac{P_{N+1}(x)}{(x-x_j)P_{N+1}'(x_j)}\right\rangle,\qquad
       0\le j\le N .
\]
For a differential description with density $w$, Pearson gives
$(\phi w)'=\psi w$ on each supporting interval. The corresponding boundary and normalisation conditions
then select its orthogonality data.

\begin{table}[htbp]
\caption{Inputs and outputs of the recognition methods.}
\label{tab:method-comparison}
\small
\renewcommand{\arraystretch}{1.12}
\begin{tabularx}{\linewidth}{@{}>{\raggedright\arraybackslash}p{.225\linewidth}>{\raggedright\arraybackslash}p{.30\linewidth}>{\raggedright\arraybackslash}X@{}}
\toprule
Procedure & Input & Output\\
\midrule
Equation recognition \citep{KS02,Tch19}
& Recurrence in a chosen operator or basis setting. The cited $q$-routine takes $q$ as input.
& Equation coefficients and a fitted affine change. \citet{KS02} also give the continuous
density and interval, and the discrete or $q$-discrete weight ratio
(Algorithms~2 and~3, Step~9).\\[2pt]
Family recognition \citep{NTK26}
& Recurrence and the classes of families used for comparison.
& Family, parameters and affine change, together with the equation, weight or weight
ratio, support and leading-coefficient ratio.\\[2pt]
Reconstruction, Sections~\ref{sec:quadratic} and~\ref{sec:q-inverse}
& The recurrence coefficients $B_n,C_n$.
& Candidate maps and Pearson pairs, including the possible values of $q$.\\[2pt]
Verification, Section~\ref{sec:verification}
& The recurrence and a candidate $(X,\phi,\psi)$.
& A full recurrence identity or a Pearson moment test, finite for complete finite input.\\
\bottomrule
\end{tabularx}
\end{table}

The distinction matters in the applications. Real recurrence coefficients in the
Mellin and scattering examples lead to an imaginary affine step. In Alhaidari's
first family the decay of $C_n$ excludes every ordinary and $q$-map considered here,
while the symmetric specialisations have an alternating Pearson equation. In the
switched recurrences even the parameter ranges that retain classicality can be read
from the coefficients. These are conclusions about equations that a given family
can satisfy. They can be drawn before the family has been identified in a catalogue.

The earlier papers began with examples and asked what survives a change in their
presentation. In the first paper the even--odd decomposition and a
single annihilation identity explain the structure shared by several $q\to-1$ limits
\citep[Section~3]{CGI}. In the second, two solutions of one Pearson equation have
the same initial moments. Their relative mass accounts for the freedom in the middle
of the finite recurrence \citep[Section~7]{CGII}. A new name for a family makes it
easier to cite. It has no force as evidence for a new form of classicality. Such
a claim must say what a limit, truncation or transformation does to the Pearson
equation of the functional, or equivalently to the Bochner equation of its
polynomials. The inverse problem lets us ask that question directly of the
recurrence, even when the family has never been named.

The four \textsc{Mathematica} notebooks cover the reconstruction and the first two
worked examples. One question left open is how much of an unknown map can be recovered
from the finite Pearson matrix alone. For a fixed map this matrix is linear in the
pair; when the map also varies, the small example shows why uniqueness requires further
hypotheses. Reconstruction at roots of unity, beyond the alternating construction of
the first paper, also calls for a separate analysis.

\section*{Acknowledgements}
The author is grateful to his doctoral advisor,
Kenier Castillo, for these years of work, generous guidance
and personal kindness.
He especially values the time spent discussing not only
how to prove a result, but what it means to understand it, encouraging a view of mathematics
based on general ideas\footnote{That mathematics should seek general ideas may seem too
obvious to mention. After three papers devoted to particular examples, I think it bears
repeating. However many examples one collects, one still has to explain what they have in
common and why.}, careful criticism and respect
for the work of others.
The wish to make this area clearer, more coherent and
more beautiful owes much to those conversations.

\smallskip
\noindent\textit{Funding.} The Centre for Mathematics of the University of Coimbra supported
this work through FCT/MCTES (DOI \nolinkurl{10.54499/UIDB/00324/2020}). The author also
acknowledges FCT grant UI/BD/154694/2023.

\smallskip
\noindent\textit{Use of artificial intelligence.} The author used ChatGPT 6.2 (OpenAI) to
generate the four accompanying \textsc{Mathematica} notebooks, to prepare most of
Section~\ref{sec:applications} and to assist with the derivations and writing of
Appendix~\ref{app:limits}.

\newpage
\appendix
\section{Calculations in the verification notebooks}
\label{app:q-elimination}
The notebooks derive the parameter formulas and check them by substitution. In the
ordinary calculation below,
\texttt{Btheory}, \texttt{Ctheory} and \texttt{Stheory} denote the predicted
coefficients and their partial sums.

\par\addvspace{7pt}
\paragraph{\bfseries Recovering the initial parameters.}
Listing~\ref{lst:app-initial} gives $\psi_0=-B_0$ and solves for $\beta,\phi_1$
with $\phi_2$ free. Using these rules in $C_1,C_2$ then gives $\phi_0,\Delta$
in turn. Substitution in the five original differences gives five zeros under the
hypotheses of Lemma~\ref{lem:quadratic-parameters}.

\begin{lstlisting}[style=notebook,caption={Solving for $\beta$ and $\phi_1$ with $\phi_2$ free.},label={lst:app-initial}]
psiSolution = First[Solve[Btheory[0] == B0, psi0]];
solutionBetaPhi1 = First[Solve[
  {Btheory[1] == B1, Btheory[2] == B2} /. psiSolution,
  {beta, phi1}]];
rulesB = Join[psiSolution, solutionBetaPhi1];
\end{lstlisting}

\par\addvspace{7pt}
\paragraph{\bfseries Forming the candidate equations.}
For $Q_n^S$ we express the rules in terms of $B_0,S_1,S_2$. For $Q_n^C$ we first
put $B_1=B_2=B_0$, which gives $\beta=0$. Listing~\ref{lst:app-polynomials}
clears the two differences. Here \texttt{Qpaper} and \texttt{Fpaper} are the
polynomials with coefficients \eqref{eq:ordinary-cubic-coefficients}
and \eqref{eq:constantB-cubic-coefficients}, respectively.

\begin{lstlisting}[style=notebook,caption={Checking the degree and coefficients of each polynomial.},label={lst:app-polynomials}]
predictedSum = Cancel[Stheory[n] /. rulesInSums];
Qderived = Expand[Cancel[
  (1 + phi2)*dN[2*n]*(Sn - predictedSum)]];
constantCFromTheory = Cancel[Ctheory[n] /. constantRules];
Fderived = Expand[Cancel[
  2*dN[2*n - 3]*dN[2*n - 1]*(Cn - constantCFromTheory)]];
{{Exponent[Qderived, phi2], Factor[Qderived - Qpaper]},
 {Exponent[Fderived, phi2], Factor[Fderived - Fpaper]}}
\end{lstlisting}

The output is $(2,0)$ for $Q_n^S$ and $(3,0)$ for $Q_n^C$. The first entry
gives the generic degree in $\phi_2$ and the zero establishes equality of every
coefficient. To see when $Q_n^S$ vanishes identically, the notebook sets all three
coefficients to zero. The determinant $n^2(n-1)^2(n-2)^2(n+1)^2/8$ gives the unique
solution $(S_1,S_2,S_n)=B_0(2,3,n+1)$ for $n\ge3$. For $Q_n^C$ the cubic term
forces $C_2=0$. The constant and linear equations have determinant $8n(n-1)(n-2)$
and give $C_1=C_n=0$. The notebook also checks both reductions at $n=3$ and the
para--Racah and para--Krawtchouk examples.

\par\addvspace{7pt}
\paragraph{\bfseries The $q$-quadratic calculation.}
The second notebook carries out the elimination in Lemma~\ref{lem:q-parameters}
with $\alpha_1$ free, checks the telescoping sum, and derives $\widehat Q_n^S$
and $\widehat Q_n^C$. For Lemma~\ref{prop:q-constant} it computes the cubic
coefficient and evaluates the remaining polynomial at $\phi_2=\pm(t-t^{-1})/2$.
The reduction at $n=3$ and the $q$-para--Racah example are checked there as well.

\newpage
\section{Limiting formulas for classical recurrence coefficients}
\label{app:limits}

In Sections~\ref{sec:quadratic} and~\ref{sec:q-inverse} we used finitely many
$B_n,C_n$ to find candidates for $(X,\phi,\psi)$. The same equations apply to
infinite and complete finite recurrences whenever the stated divisors are nonzero.
For an infinite recurrence we can also take limits as $n\to\infty$. In some cases
these limits give a parameter directly. In others they leave only a few values
to try in the equations from the first coefficients.

Throughout this appendix, \eqref{eq:TTRR} is infinite, $C_n\ne0$ for every $n\ge1$
and $\mathbf u$ is its normalised functional. We use the pair
\eqref{eq:normalised-pair} and the notation of Sections~\ref{sec:quadratic}
and~\ref{sec:q-inverse}. In particular, $S_n=\sum_{k=0}^n B_k$, and
classicality implies $d_n\ne0$ for every $n\ge0$.

\subsection*{Ordinary quadratic and affine maps}
Lemma~\ref{lem:quadratic-parameters} leaves $\phi_2$ to be found.
We can sometimes recover it from the first two terms of $B_n$ as $n\to\infty$.
The formula for $\lim B_n/n^2$ appears in
\citet[Corollary~2.2 of the preprint]{CMP25}.

\begin{proposition}[Limits for ordinary maps]\label{prop:limits-ordinary}
Suppose $\mathbf u$ is classical for an ordinary map \eqref{eq:quadratic-map}
and the pair \eqref{eq:normalised-pair}. Then the limits
\[
 a=\lim_{n\to\infty}\frac{B_n}{n^2},\qquad
 b=\lim_{n\to\infty}\frac{B_n-a n^2}{n}
\]
exist. If $\phi_2\ne0$, then
\[
 a=-2\beta,\qquad b=2\beta(1-\phi_2^{-1}).
\]
Thus, for $\phi_2\ne0$ and $a\ne0$, we have $a+b\ne0$ and recover
$\beta=-a/2$, $\phi_2=a/(a+b)$. For $\phi_2\ne0$ and $\beta=0$,
\begin{equation}\label{eq:limits-affine}
 \Delta=-16\lim_{n\to\infty}\frac{C_n}{n^2}.
\end{equation}
If $\phi_2=0$, then $B_n=-8\beta n^2+(4\beta-2\phi_1)n-\psi_0$
for every $n\ge0$, so $\beta=-a/8$ and $\phi_1=2\beta-b/2$.
\end{proposition}

\begin{proof}
Put $W_n=(n+1)e_n/d_{2n}$. By \eqref{eq:Bn-quadratic}
(see also \citealp[Theorem~4.2]{CMP22}),
\[
 B_n=W_{n-1}-W_n-2\beta n(n-1),\qquad n\ge1.
\]
If $\phi_2\ne0$, polynomial division gives
$W_n=(\beta/\phi_2)n^2+a_1n+a_0+O(n^{-1})$.
Subtracting at consecutive indices gives $a$ and $b$.
If $\phi_2=0$, then $d_n=1$ and subtraction gives the stated polynomial,
also at $n=0$ since $B_0=-\psi_0$.

For $\beta=0$ and $\phi_2\ne0$, the sequence $x_n=-e_n/d_{2n}$ is bounded.
Equation~\eqref{eq:Cn-quadratic} becomes
\[
 C_{n+1}=-\frac{(n+1)d_{n-1}}{d_{2n-1}d_{2n+1}}
       \left(\phi(x_n)+\frac{n\Delta d_n}{4}\right).
\]
The factor outside the brackets tends to $-1/(4\phi_2)$.
Dividing by $n^2$ and taking the limit gives \eqref{eq:limits-affine}.
\end{proof}

Both $\widehat B_n$ and $\widehat C_n$ are rational in $n$.
A nonconstant rational function of $n$ with finite limit $L$ differs
from $L$ by $bn^{-m}+O(n^{-m-1})$ for some $m\ge1$ and $b\ne0$.
Thus, if either coefficient satisfies $a_n-L\sim br^n$ with $0<|r|<1$
and $b\ne0$, we can exclude all ordinary maps and the differential case.

\par\addvspace{7pt}
\paragraph{\bfseries Two possible affine steps.}
Consider $B_n=0$, $C_n=n(n+v)$, $v>-1$, from
Section~\ref{subsec:kratzer-application}, case~\textup{(ii)}.
Here $a=b=0$, so both cases of Proposition~\ref{prop:limits-ordinary}
give $\beta=0$. With $C_1=v+1$ and $C_2=2(v+2)$,
\eqref{eq:constantB-data} reduces to
\[
 \psi_0=\phi_1=0,\qquad
 \phi_0=-(1+\phi_2)(v+1),\qquad
 \Delta=-4-12(v+2)\phi_2.
\]
If $\phi_2\ne0$, the limit of $C_n/n^2$ is one, so
\eqref{eq:limits-affine} gives $\Delta=-16$ and hence $\phi_2=1/(v+2)$.
Taking $\phi_2=0$ gives $\Delta=-4$. With $X(s)=\sqrt{\Delta}\,s$
and $\psi(x)=x$ we recover both descriptions,
\[
 \begin{aligned}
 X(s)&=4is, &\qquad \phi(x)&=\frac{x^2-(v+1)(v+3)}{v+2},\\[7pt]
 X(s)&=2is, & \phi(x)&=-(v+1).
 \end{aligned}
\]
\subsection*{\texorpdfstring{$q$-quadratic and $q$-linear maps}{q-quadratic and q-linear maps}}
Consider now \eqref{eq:q-lattice}, with $t^2=q$ and $q\ne0$ outside the
roots of unity. Interchanging $\mathrm{c}_1,\mathrm{c}_2$ and replacing
$q,t$ by their reciprocals gives the same map and operators.
When $|q|\ne1$ we may therefore take $|q|<1$.
To find possible values of $q$ from $B_n$ or $C_n$, put
\[
 r(a)=\lim_{n\to\infty}
 \frac{a_{n+2}-a_{n+1}}{a_{n+1}-a_n}
\]
whenever the quotient is defined for all sufficiently large $n$ and the
limit exists. We write $r(B)$ or $r(C)$ according to the sequence used.

\begin{lemma}[Ratios of successive differences]\label{lem:limits-ratio}
Let $a_n=R(q^n)$ for all sufficiently large $n$, with $R$ a nonconstant
rational function. If $0<|q|<1$ and $a_n\to L\in\mathbb C$, then
$r(a)=q^m$, where $m\ge1$ is the order of the zero of $R-L$ at zero.
If $|q|=1$ and $q$ is not a root of unity, $a_n$ has no finite limit.
\end{lemma}

\begin{proof}
For $|q|<1$, the finite limit gives $R(z)=L+bz^m+O(z^{m+1})$ at zero,
with $b\ne0$. Hence $a_{n+1}-a_n\sim b(q^m-1)q^{mn}$, which gives the ratio.
For $|q|=1$, the powers of $q$ are dense on the unit circle. A finite
limit $L$ would give $R(z)=L$ at every point of the circle where $R$ is
continuous, forcing $R$ to be constant.
\end{proof}

By \eqref{eq:Bn-qquadratic}--\eqref{eq:q-transformed-phi}, the predicted
coefficients are rational in $q^n$ for $n\ge1$. Thus $a_n-L\sim bn^{-s}$
with $b\ne0$ and $s>0$ excludes every $q$ under consideration.
The same argument applies to $1/a_n$ when $|a_n|\to\infty$.
For example, we use $1/C_n\sim4/n^2$ in Section~\ref{subsec:mellin-application}
and $C_n\sim(4\sin^2\theta)^{-1}n^{-4}$ in
Section~\ref{subsec:alhaidari-application}.

From now on take $0<|q|<1$ and put $h=t-t^{-1}$. To see which powers
$q^m$ can occur in Lemma~\ref{lem:limits-ratio}, write
\begin{equation}\label{eq:limits-d}
 d_n=u_-t^{-n}+u_+t^n,\qquad
 u_-=\frac12-\frac{\phi_2}{h},\qquad u_+=\frac12+\frac{\phi_2}{h}.
\end{equation}
In Section~\ref{sec:q-inverse} we used \eqref{eq:Sn-qquadratic} at a few
indices. Here we take the limit of the same expression, written as
\begin{equation}\label{eq:limits-sum}
 \widehat S_n=(n+1)\mathrm{c}_3-V_n,\qquad
 V_n=\frac{\gamma_{n+1}e_n}{d_{2n}},\qquad n\ge0.
\end{equation}
For $0<q<1$, \citet[Corollary~2.1 of the preprint]{CMP25} give the limit
of $B_n$, its term of order $q^n$ and the sum of $B_n-\mathrm{c}_3$
under their hypotheses. We also consider the case in which the term
of order $q^n$ vanishes.

\begin{theorem}[Recovering possible values of $q$ from $B_n$]\label{thm:limits-B}
Suppose $\mathbf u$ is classical for the map \eqref{eq:q-lattice},
$0<|q|<1$, and the pair \eqref{eq:normalised-pair}.
If $B_n\to L$ and $B_n$ is not eventually
constant, then $L=\mathrm{c}_3$, $u_-\ne0$, and
$\ell=\lim_{n\to\infty}((n+1)L-S_n)$ exists. There are constants
$a,b$, not both zero, for which
\begin{equation}\label{eq:limits-T}
 T_n=(n+1)L-S_n-\ell
     =\frac{a q^n+bq^{2n}}{1+\rho q^{2n}},\qquad
 \rho=\frac{u_+}{u_-},\qquad n\ge0.
\end{equation}
If $a\ne0$, then $r(B)=q$. If $a=0$, then $r(B)=q^2$ and
\begin{equation}\label{eq:limits-inverse}
 \frac1{T_n}=\frac1b\,r(B)^{-n}+\frac{\rho}{b}.
\end{equation}
\end{theorem}

\begin{proof}
Write $e_n=E_-t^{-n}+E_+t^n$. In terms of $z=q^n$,
\begin{equation}\label{eq:limits-V}
 V_n=V(z)=\frac{(tz-t^{-1})(E_-+E_+z)}{h(u_-+u_+z^2)}.
\end{equation}
By \eqref{eq:limits-sum}, $B_n=\mathrm{c}_3+V(z/q)-V(z)$ for $n\ge1$.
If $u_-=0$, then $V$ is a polynomial in $z^{-1}$. A nonconstant term
would make the difference unbounded as $q^n\to0$, and a constant $V$
would make $B_n$ constant for $n\ge1$. Thus $u_-\ne0$. Now $V$ is
regular at zero, so $L=\mathrm{c}_3$, $\ell=V(0)$ and
$T_n=V(q^n)-V(0)$. Subtraction in \eqref{eq:limits-V} gives
\eqref{eq:limits-T}. Since $B_n-L=T_{n-1}-T_n$, the first nonzero
power of $z$ is the same in $B_n-L$ and in $T_n$.
Lemma~\ref{lem:limits-ratio} gives the two limits, and
\eqref{eq:limits-inverse} follows by inversion.
\end{proof}

Thus $r=r(B)$ leaves only $q=r$ or $q^2=r$ inside the unit disk.
We can compute $T_n$ from the input alone. Equivalently,
$T_n=\sum_{j=n+1}^\infty(B_j-L)$, with absolute convergence by
\eqref{eq:limits-T}. If $1/T_n$ has no expression of the form
$A r^{-n}+D$, \eqref{eq:limits-inverse} rules out both square roots
of $r$. For each remaining $q$, we can also use $T_n$ to recover $\phi_2$.

\begin{corollary}[Recovering $\mathrm{c}_3,\Pi$ and $\phi_2$]\label{cor:limits-q}
If $\mathbf u$ is classical for the map \eqref{eq:q-lattice},
$0<|q|<1$, and the pair \eqref{eq:normalised-pair}, with $u_-\ne0$, then
\[
 \lim_{n\to\infty}B_n=\mathrm{c}_3,\qquad \lim_{n\to\infty}C_n=\Pi.
\]
Under the assumptions of Theorem~\ref{thm:limits-B}, write
$T_n=\sum_{j\ge1}a_j q^{jn}$ for sufficiently large $n$.
If $a_k$ is the first nonzero coefficient, then $k=1$ or $2$, and
\begin{equation}\label{eq:limits-phi}
 \rho=-\frac{a_{k+2}}{a_k},\qquad
 \phi_2=\frac h2\,\frac{\rho-1}{\rho+1}.
\end{equation}
\end{corollary}

\begin{proof}
The first limit follows from \eqref{eq:limits-V}. For the second, put
$w_n=-e_n/d_{2n}$ and $A_n=(h^2/4)\gamma_{2n}+\phi_2\alpha_{2n}$.
For $z=q^n$ we have $w_n=O(|t|^n)$ and $A_n=-hu_-/(2z)+O(z)$.
Since $\alpha_1^2-1=h^2/4$, we obtain from \eqref{eq:q-transformed-phi}
and \eqref{eq:limits-d}
\[
 \phi^{[n]}(\mathrm{c}_3+w_n)=\frac{hu_-\Pi}{z}+O(1),\qquad
 -\frac{\gamma_{n+1}d_{n-1}}{d_{2n-1}d_{2n+1}}
 =\frac{z}{hu_-}+O(z^2).
\]
Multiplying in \eqref{eq:Cn-qquadratic} gives $C_{n+1}\to\Pi$.
Finally, multiply the series for $T_n$ by $1+\rho z^2$ in
\eqref{eq:limits-T}. The coefficient of $z^{k+2}$ gives $a_{k+2}=-\rho a_k$.
Equation~\eqref{eq:limits-d} then gives $\phi_2$, since $u_-+u_+=1$.
\end{proof}

For a proposed $q$, we obtain $a_j$ by subtracting the preceding terms
from $T_n$, dividing by $q^{jn}$ and letting $n\to\infty$.
When $u_-\ne0$, the limit of $C_n$ also distinguishes the maps.
A zero limit gives a $q$-linear map, since $\Pi=0$.
A nonzero limit requires both terms $q^s,q^{-s}$ in $X$.

\begin{proposition}[Recovering possible values of $q$ from $C_n$]\label{prop:limits-C}
Suppose $\mathbf u$ is classical for the map \eqref{eq:q-lattice},
$0<|q|<1$, and the pair \eqref{eq:normalised-pair}. Assume $B_n=B_0$ for
every $n$ and $C_n$ has a finite limit and is not eventually constant.
Then $\mathrm{c}_3=B_0$, $u_-\ne0$,
and $r(C)=q$ or $r(C)=q^2$. More precisely, for $z=q^n$,
$\lambda=\rho/q^2$ with $\rho=u_+/u_-$, and constants $A,D$,
\begin{equation}\label{eq:limits-C}
 C_n-\Pi=\frac{Az(1-\lambda z^2)+Dz^2}
 {(1+\lambda qz^2)(1+\lambda q^{-1}z^2)},\qquad n\ge2.
\end{equation}
\end{proposition}

\begin{proof}
By \eqref{eq:q-constant-data}, $\mathrm{c}_3=B_0$ and $e_n=0$ for every $n$.
Put $H=d_1C_1=-\phi(\mathrm{c}_3)$. With $A_j$ as in the preceding proof,
$2(A_j-\phi_2)=h^2\gamma_jd_j$. Using this identity in
\eqref{eq:Cn-qquadratic}--\eqref{eq:q-transformed-phi} gives
\begin{equation}\label{eq:limits-centred}
 C_n=\frac{\gamma_nd_{n-2}}{d_{2n-3}d_{2n-1}}
       \bigl(H+h^2\Pi\gamma_{n-1}d_{n-1}\bigr),\qquad n\ge2.
\end{equation}
If $u_-=0$, then $d_j=t^j$ and \eqref{eq:limits-centred} is a polynomial
of degree at most two in $z^{-1}$. Its finite limit would force it to be
constant. Thus $u_-\ne0$. Substituting $d_j=u_-t^{-j}(1+\rho q^j)$ in
\eqref{eq:limits-centred} gives
\[
 C_n=\frac{(1+(\lambda-1)z-\lambda z^2)(\Pi+bz-\Pi\lambda z^2)}
             {(1+\lambda qz^2)(1+\lambda q^{-1}z^2)},\qquad
 b=\frac{(\rho-1)\Pi-H/(hu_-)}{q}.
\]
After subtracting $\Pi$, the constant and quartic coefficients of the
numerator vanish, and the cubic coefficient is $-\lambda$ times the
linear one. This proves \eqref{eq:limits-C}. Its numerator starts with
$z$ or $z^2$, so Lemma~\ref{lem:limits-ratio} gives the result.
\end{proof}

\par\addvspace{7pt}
\paragraph{\bfseries Finding $q$ from $B_n$.}
In Section~\ref{subsec:unknown-q-example} we recovered $q$ from the first
coefficients and the sums $S_1,\ldots,S_5$. We can also find it from $B_n$
alone. With $f$ and $\tau$ as in that example, put $r=e^{-\tau}=1/65$ and
$z=r^n$. Since $S_n=n+1/2-f(n\tau)$, we have $L=\lim B_n=1$, $\ell=65/64$
and
\begin{equation}\label{eq:limits-example}
 T_n=f(n\tau)-\frac{33}{64}=\frac{z-(33/32)z^2}{1+z^2}.
\end{equation}
The term in $z$ gives $r(B)=r$. If $q^2=r$, \eqref{eq:limits-inverse}
requires $T_n/z=b/(1+\rho z)$ for every $z=r^n$, with $b\ne0$.
This would be an identity of rational functions. But $T_n/z$ in
\eqref{eq:limits-example} vanishes at $z=32/33$, which rules out $q^2=r$.
Hence $B_n$ alone leaves $q=1/65$ and its reciprocal.

For $q=1/65$, the coefficients of $z$ and $z^3$ in \eqref{eq:limits-example}
give $\rho=1$ and $\phi_2=0$ by \eqref{eq:limits-phi}.
By Corollary~\ref{cor:limits-q}, the limits of $B_n$ and $C_n$ give
$\mathrm{c}_3=1$, $\Pi=46$.
For the positive half-step the initial equations for $B_0,S_1,C_1$
then give $\psi_0=\phi_1=0$, $\phi_0=-4$. Thus we recover the triple
verified in Section~\ref{subsec:unknown-q-example},
\[
 X(s)=q^s+46q^{-s}+1,\qquad \phi(x)=-4,\qquad \psi(x)=x.
\]
Indeed, $d_n=e_n=\cosh(n\tau/2)$ and $V_n=1/2+f(n\tau)$, so
\eqref{eq:limits-sum} gives the required $S_n$ at every index.
Substitution in \eqref{eq:Cn-qquadratic} gives $C_{n+1}=g(n\tau)$
for $n\ge1$, and \eqref{eq:q-initial} gives $C_1=4\sqrt{65}/33=g(0)$.
The term in $r^n$ in $B_n-1$ also excludes an ordinary map.

\Needspace{16\baselineskip}
\par\addvspace{7pt}
\paragraph{\bfseries When two positive values of $q$ give the same recurrence.}
Fix $0<p<1$ and take $B_n=0$ for $n\ge0$, $C_n=1-p^{2n}$ for $n\ge1$.
Now $(C_{n+2}-C_{n+1})/(C_{n+1}-C_n)=p^2$ for every $n\ge1$.
Proposition~\ref{prop:limits-C} leaves $q=p^2,p,-p$ inside the unit disk.
To check each value, take $t^2=q$ and
\[
 X(s)=q^s+q^{-s},\qquad
 \phi(x)=\frac{(1-q)x^2-2(1-p^2)}{2t},\qquad \psi(x)=x.
\]
Then $d_n=t^{-n}$, $e_n=0$, $\Pi=1$ and $\widehat C_1=1-p^2$.
Equation~\eqref{eq:Bn-qquadratic} gives $\widehat B_n=0$, and
\eqref{eq:limits-centred} gives
\[
 \widehat C_n=(1-q^n)
   \left(1+\frac{q-p^2}{q(1-q)}\,q^n\right),\qquad n\ge2.
\]
For $q=p^2$ the second factor is one. For $q=\pm p$ it equals $1+q^n$.
Thus every candidate gives $C_n=1-p^{2n}$ for all $n\ge1$.
These are all the possible $q$ up to inversion. The two positive values
also occur in the continuous $q$-Hermite recurrence at $q=p^2$ and the
Al-Salam--Chihara recurrence at $q=p$ with parameters $\sqrt p,-\sqrt p$,
after writing $x=2y$ \citep[Sections~14.8 and~14.26]{KLS10}.
The choice $q=-p$ uses a complex half-step. No ordinary map gives this
recurrence, since $C_n-1=-p^{2n}$.

\smallskip
In the first $q$ example the form of $T_n$ determines $q$ up to inversion.
In the second, all three values left by $r(C)$ give the same recurrence.
Changing $C_1$ alone preserves all the limits used here but changes the
initial identity $C_1=-\phi(-\psi_0)/d_1$. We still have to check each
candidate against the full recurrence or the Pearson equation, as in
Theorems~\ref{thm:infinite-verification} and~\ref{thm:finite-test}.


\begin{thebibliography}{99}
\small\raggedright

\bibitem[Alhaidari(2019)]{Al19}
Alhaidari AD (2019) Open problem in orthogonal polynomials.
Rep Math Phys 84:393--405.
\url{https://doi.org/10.1016/S0034-4877(19)30100-4}

\bibitem[Alhaidari and Ismail(2023)]{AI23}
Alhaidari AD, Ismail MEH (2023) Solutions of the scattering problem
in a complete set of Bessel functions with a discrete index.
J Math Phys 64:112102.
\url{https://doi.org/10.1063/5.0124565}

\bibitem[Bostan and Chapoton(2025)]{BC25}
Bostan A, Chapoton F (2025) Continued fractions, orthogonal
polynomials and Dirichlet series. Exp Math 34:384--403.
\url{https://doi.org/10.1080/10586458.2024.2379793}

\bibitem[Castillo(2026)]{C26}
Castillo K (2026) Half-step-invariant sets, admissible maps, and
classical orthogonal polynomials. arXiv:2605.27542v2.
\url{https://arxiv.org/abs/2605.27542v2}

\bibitem[Castillo and Gordillo-N\'u\~nez(2025)]{CG25}
Castillo K, Gordillo-N\'u\~nez G (2025) On recurrence coefficients
of classical orthogonal polynomials. Lett Math Phys 115:132.
\url{https://doi.org/10.1007/s11005-025-02025-9}

\bibitem[Castillo and Gordillo-N\'u\~nez(2026a)]{CGI}
Castillo K, Gordillo-N\'u\~nez G (2026a) The manufacture of examples:
the $(-1)$-classical orthogonal polynomials. Accepted for publication
in Res Math Sci. arXiv:2605.29792v2.
\url{https://arxiv.org/abs/2605.29792v2}

\bibitem[Castillo and Gordillo-N\'u\~nez(2026b)]{CGII}
Castillo K, Gordillo-N\'u\~nez G (2026b) The manufacture of examples II:
the “para-classical” orthogonal polynomials. arXiv:2610.16704v1.
\url{https://arxiv.org/abs/2610.16704v1}

\bibitem[Castillo et~al.(2022)Castillo, Mbouna, and Petronilho]{CMP22}
Castillo K, Mbouna D, Petronilho J (2022) On the functional equation
for classical orthogonal polynomials on lattices. J Math Anal Appl 515:126390.
\href{https://arxiv.org/abs/2102.00033}{arXiv:2102.00033}.
\url{https://doi.org/10.1016/j.jmaa.2022.126390}

\bibitem[Castillo et~al.(2025)Castillo, Mbouna, and Petronilho]{CMP25}
Castillo K, Mbouna D, Petronilho J (2025) On classical orthogonal
polynomials on lattices and some characterization theorems. In: Mathematical
Analysis, Optimization, Approximation and Applications. World Scientific.
\href{https://arxiv.org/abs/2209.04615}{arXiv:2209.04615}.
\url{https://doi.org/10.1142/9789811293009_0007}

\bibitem[Hindmarsh and Lettington(2026)]{HL26}
Hindmarsh JL, Lettington MC (2026) A new family of orthogonal
polynomials related to Mellin transforms of Gegenbauer polynomials.
Integral Transforms Spec Funct 37:126--141.
\url{https://doi.org/10.1080/10652469.2025.2515956}

\bibitem[Koekoek et~al.(2010)Koekoek, Lesky, and Swarttouw]{KLS10}
Koekoek R, Lesky PA, Swarttouw RF (2010) Hypergeometric Orthogonal
Polynomials and Their $q$-Analogues. Springer, Berlin.

\bibitem[Koepf and Schmersau(2002)]{KS02}
Koepf W, Schmersau D (2002) Recurrence equations and their classical
orthogonal polynomial solutions. Appl Math Comput 128:303--327.
\url{https://doi.org/10.1016/S0096-3003(01)00078-9}

\bibitem[Lasser and Obermaier(2025)]{LO25}
Lasser R, Obermaier J (2025) Property (P) for orthogonal polynomials
and switching of recurrence coefficients. Mediterr J Math 22:165.
\url{https://doi.org/10.1007/s00009-025-02938-8}

\bibitem[Lemay et~al.(2016)Lemay, Vinet, and Zhedanov]{LVZ16}
Lemay J-M, Vinet L, Zhedanov A (2016) The para-Racah polynomials.
J Math Anal Appl 438:565--577.
\url{https://doi.org/10.1016/j.jmaa.2016.02.024}

\bibitem[Lemay et~al.(2018)Lemay, Vinet, and Zhedanov]{LVZ18}
Lemay J-M, Vinet L, Zhedanov A (2018) A $q$-generalization of the
para-Racah polynomials. J Math Anal Appl 462:323--336.
\url{https://doi.org/10.1016/j.jmaa.2018.02.007}

\bibitem[Mbouna(2024)]{Mb24}
Mbouna D (2024) On an orthogonal polynomial sequence and its recurrence
coefficients. Lett Math Phys 114:54.
\url{https://doi.org/10.1007/s11005-024-01801-3}

\bibitem[Mbouna(2025)]{Mb25}
Mbouna D (2025) On an orthogonal polynomial sequence and its recurrence
coefficients: II. Lett Math Phys 115:70.
\url{https://doi.org/10.1007/s11005-025-01963-8}

\bibitem[Nwoku et~al.(2026)Nwoku, Tcheutia, and Koepf]{NTK26}
Nwoku NP, Tcheutia DD, Koepf W (2026) Recurrence equations and their
classical continuous, discrete, and $q$-discrete orthogonal polynomial
solutions. Comput Appl Math 45:354.
\url{https://doi.org/10.1007/s40314-026-03760-y}

\bibitem[Tcheutia(2019)]{Tch19}
Tcheutia DD (2019) Recurrence equations and their classical orthogonal
polynomial solutions on a quadratic or a $q$-quadratic lattice.
J Difference Equ Appl 25:969--993.
\url{https://doi.org/10.1080/10236198.2019.1627346}

\bibitem[Van Assche(2019)]{VA19}
Van Assche W (2019) Solution of an open problem about two families of
orthogonal polynomials. SIGMA 15:005.
\url{https://doi.org/10.3842/SIGMA.2019.005}

\bibitem[Vinet and Zhedanov(2012)]{VZ12}
Vinet L, Zhedanov A (2012) Para-Krawtchouk polynomials on a bi-lattice
and a quantum spin chain with perfect state transfer.
J Phys A Math Theor 45:265304.
\url{https://doi.org/10.1088/1751-8113/45/26/265304}

\end{thebibliography}
\end{document}